\documentclass[a4paper,12pt,twoside]{article}
\usepackage[top=2.5cm,bottom=2.5cm,left=2.5cm,right=2.5cm]{geometry}

\usepackage{authblk}

\usepackage{amssymb,mathrsfs}
\usepackage{graphicx}
\usepackage{amsmath,amsthm,amssymb,lineno}
\usepackage{latexsym}
\usepackage{graphicx,booktabs,multirow}

\usepackage{lipsum}
\usepackage{enumitem}
\setlist[enumerate]{itemsep=0mm}

\usepackage{txfonts,pxfonts,upgreek} 
\usepackage{float}

\usepackage{tikz}
\usetikzlibrary{intersections, spath3}
\usetikzlibrary{calc}
\usetikzlibrary{shapes.geometric,arrows.meta}
\usetikzlibrary{decorations.pathmorphing}
\usetikzlibrary{decorations.markings}
\usetikzlibrary{hobby}
\usepackage{graphicx,booktabs,multirow}
\usepackage{appendix}
\usepackage{yhmath}
\usepackage{adjustbox}

\usepackage{color}

\usepackage{setspace}

\newtheorem{thm}{Theorem}[section] %
\newtheorem{theorem}[thm]{Theorem}
\newtheorem{lemma}[thm]{Lemma}

\newtheorem{problem}[thm]{Problem}
\newtheorem{corollary}[thm]{Corollary}
\newtheorem{definition}[thm]{Definition}
\newtheorem{claim}{Claim}
\newtheorem{proposition}[thm]{Proposition}
\newtheorem{remark}{Remark}[section]

\usetikzlibrary{backgrounds}
\usetikzlibrary{arrows}
\usetikzlibrary{shapes,shapes.geometric,shapes.misc}
\pgfdeclarelayer{edgelayer}
\pgfdeclarelayer{nodelayer}
\pgfsetlayers{background,edgelayer,nodelayer,main}
\tikzstyle{none}=[inner sep=0mm]

\usepackage[colorlinks,
linkcolor=red!60!black,
anchorcolor=blue,
citecolor=blue!60!black
]{hyperref}
\definecolor{lightpurple}{rgb}{0.8, 0.7, 1.0} 
\definecolor{skyblue}{rgb}{0.529, 0.807, 0.922}

\newcounter{countcase}

\newcounter{countclaim}

\let\oldbibliography\thebibliography
\renewcommand{\thebibliography}[1]{%
  \oldbibliography{#1}%
  \setlength{\itemsep}{-2pt}%
  \setlength{\baselineskip}{11pt}
  \setlength{\lineskiplimit}{-\maxdimen}
}

\usetikzlibrary{backgrounds}
\usetikzlibrary{arrows}
\usetikzlibrary{shapes,shapes.geometric,shapes.misc}
\usetikzlibrary{patterns}
\usetikzlibrary{decorations.pathmorphing}
\pgfdeclarelayer{edgelayer}
\pgfdeclarelayer{nodelayer}
\pgfsetlayers{background,edgelayer,nodelayer,main}
\tikzstyle{none}=[inner sep=0mm]
\tikzstyle{whitenode}=[fill={rgb,255: red,245; green,245; blue,245},
draw=black, shape=circle, minimum size=0.15cm, inner sep=1pt]
\tikzstyle{whitenode_tiny}=[fill={rgb,255: red,245; green,245; blue,245},
draw=black, shape=circle, minimum size=0.15cm, inner sep=0.3pt]
\tikzstyle{bluenode}=[fill=blue, draw=black, shape=circle, minimum size=0.15cm,
inner sep=0pt]
\tikzstyle{blacknode}=[fill=black, draw=black, shape=circle, minimum
size=0.05cm, inner sep=0pt]
\tikzstyle{rednode}=[fill={rgb,255: red,244; green,55; blue,55}, draw=black,
shape=circle, minimum size=0.20cm, inner sep=1pt]
\tikzstyle{square}=[draw=black, shape=rectangle, minimum
size=0.15cm, inner sep=0pt]
\tikzstyle{greennode}=[fill={rgb,255: red,230; green,255; blue,226}, draw=black, shape=circle, minimum
size=0.15cm, inner sep=0pt]

\tikzstyle{blackedge}=[-, draw=black, fill=none, line width=0.2mm]
\tikzstyle{blackthick}=[-, draw=black, line width=0.45mm, fill=none]
\tikzstyle{rededge}=[-, draw=red]
\tikzstyle{rededge_thick}=[-, line width=0.45mm, draw=red]
\tikzstyle{blackedge_opacity}=[-, -, draw={rgb,255: red,91; green,87; blue,84},
fill=none, line width=0.4mm, opacity=0.7]
\tikzstyle{bluethick}=[-, line width=0.3mm, draw=blue]
\newcommand{\crn}{\operatorname{cr}}

\begin{document}

\title{\bf
Saturation of 1-planar drawings with weakly independent crossings\thanks{This work was supported by the National Natural Science
Foundation of China (Grant No.~12601661).}
}

\author{%
  Guiping Wang\textsuperscript{2}%
  \thanks{Email: wanggpmath@163.com.},
  Cheng Huang\textsuperscript{1}%
  \thanks{Corresponding author. Email: hcheng@csu.edu.cn.},
  Licheng Zhang\textsuperscript{2}%
  \thanks{Email: lczhangmath@163.com.}\\
  {\small \textsuperscript{1}School of Mathematics and Statistics}\\
  {\small Central South University, Changsha 410083, China}\\
  {\small \textsuperscript{2}College of Mathematics and Statistics}\\
  {\small Hunan Normal University, Changsha 410081, P.R. China}%
}

\date{}
\maketitle


\begin{abstract}
Brandenburg et al. studied saturation in \(1\)-planar drawings, in which each edge is crossed at most once.
Huang et al. subsequently established a sharp lower bound on the size of maximal \(1\)-plane graphs, 
and Ding et al. obtained analogous sharp bounds for maximal IC-plane and NIC-plane graphs.
In IC-plane graphs, distinct crossing pairs share no endpoints, whereas in NIC-plane graphs, they share at most one.
In this paper, we study saturation of \(1\)-planar drawings with \emph{weakly independent crossings} (WIC), 
in which any two distinct crossing pairs share at most two endpoints.
We prove that every maximal WIC-plane graph on $n\ge 3$ vertices has at least $(11n-18)/5$ edges.
Equality is attainable if and only if \(n\equiv3\pmod5\), and we give explicit constructions for every such order.
Although every \(1\)-planar graph admits a drawing with weakly independent crossings, 
the minimum size of a maximal WIC-plane graph is strictly smaller than that of a maximal \(1\)-plane graph for infinitely many orders.
\end{abstract}


\makeatletter
\renewcommand\@makefnmark%
{\mbox{\textsuperscript{\normalfont\@thefnmark)}}}
\makeatother


\section{Introduction}\label{sec:introduction}

All graphs considered here are finite and simple.
For a graph \(G\), let \(n(G)\) and \(e(G)\)
denote its order and size, respectively.
A \emph{drawing} of a graph \(G=(V,E)\) is a mapping \(D\) that assigns
to each vertex in \(V\) a distinct point in the plane and to each edge
\(uv\) in \(E\) a continuous arc connecting \(D(u)\) and \(D(v)\).
We often make no distinction between a graph-theoretical object (such as a vertex or an edge) and its drawing.
We consider only \emph{good} drawings, in which
no edge crosses itself, adjacent edges do not cross,
any two edges cross at most once, and no three edges
cross at a common point.
A drawing of a graph is \emph{\(1\)-planar} if each edge is crossed at most once.
A graph is \emph{\(1\)-planar} if it admits such a drawing,
and a graph together with a fixed \(1\)-planar drawing
is called a \emph{\(1\)-plane graph}.
The notion of \(1\)-planarity was introduced by Ringel~\cite{GR1965}.
Since then, \(1\)-planar graphs have been studied extensively;
see the survey~\cite{SG2017} and the book~\cite{SH2020}.

For a fixed graph \(F\), 
a classical problem in extremal graph theory asks how few edges an \(n\)-vertex \(F\)-free graph can have if adding any missing edge creates a copy of \(F\).
Such a graph is called \emph{\(F\)-saturated}, or equivalently, maximal in the class of \(F\)-free graphs.
Erd\H{o}s, Hajnal, and Moon~\cite{EHM1964} determined the minimum size of \(K_t\)-saturated graphs,
providing a sparse counterpart to Tur\'an's theorem; see the survey of Currie et al.~\cite{CFFS2021} for further developments.
Recently, analogous saturation problems have also been studied for graph drawings under prescribed crossing restrictions;
see, for example, Chaplick et al.~\cite{CKPRU2024}.
A drawing satisfying these restrictions is \emph{saturated}, or \emph{maximal}, if no missing edge can be added while keeping the existing drawing fixed and preserving the restrictions.
In contrast, maximality in a class of abstract graphs
defined by drawing restrictions allows the graph
to be redrawn when an edge is added.
In particular, a maximal \(1\)-plane graph need not
be maximal \(1\)-planar as an abstract graph.

It is well known that every maximal plane or maximal
planar graph on \(n\ge3\) vertices has exactly \(3n-6\) edges.
The situation changes when edge crossings are allowed.
Although every \(1\)-planar graph on \(n\ge3\) vertices
has at most \(4n-8\) edges
\cite{RB1984,JP1997,IF2007},
maximal \(1\)-plane and maximal \(1\)-planar graphs
can be substantially sparser.
Early bounds on the minimum size of maximal
\(1\)-plane graphs were obtained by
Eades et al.~\cite{PE2013} and
Brandenburg et al.~\cite{FJ2013}.
Eades et al. proved that every maximal \(1\)-plane graph
on \(n\) vertices has at least
\(\frac95n-\frac{18}{5}\) edges
and constructed such graphs with at most
\(\frac73n-2\) edges.
For every \(n\ge27\) with \(n\equiv3\pmod6\),
Brandenburg et al.~\cite{FJ2013} constructed a maximal \(1\)-plane graph
on \(n\) vertices with \(\frac73n-3\) edges.
They also constructed arbitrarily large
maximal \(1\)-planar graphs on \(n\) vertices
with \(\frac{45}{17}n-\frac{84}{17}\) edges.
For maximal \(1\)-plane graphs on \(n\ge4\) vertices,
they established the lower bound
\(\frac{21}{10}n-\frac{10}{3}\),
which Bar\'at and T\'oth~\cite{JB2018}
subsequently improved to \(\frac{20}{9}n-\frac{10}{3}\).
Recently, the second and third authors,
together with Ouyang and Dong~\cite{YQ2025},
determined the exact minimum size of maximal $1$-plane graphs,
proving that every such graph
on \(n\ge5\) vertices has at least
\(\lceil7n/3\rceil-3\) edges
and that this bound is attained for every \(n\ge5\).

These results motivate the study of saturation
in subclasses of \(1\)-planar drawings.
A natural way to define such subclasses is to restrict
the number of endpoints shared by distinct crossing pairs.
Let \(G\) be a \(1\)-plane graph.
For a crossing \(\alpha\) between the edges \(uv\) and \(xy\), let \(S_G(\alpha)=\{u,v,x,y\}\) be its \emph{endpoint set}.
We omit the subscript \(G\) when the graph is clear from the context.
Note that any two distinct crossings in a \(1\)-plane graph have at most three common endpoints.
A \(1\)-plane graph is called \emph{IC-plane} if no two
crossings share an endpoint, and \emph{NIC-plane} if any
two distinct crossings share at most one endpoint.
An abstract graph admitting such a drawing is called
\emph{IC-planar} or \emph{NIC-planar}, respectively.
Albertson~\cite{MO2008} introduced IC-planar graphs,
where IC stands for independent crossings,
and Zhang~\cite{XZ2014} introduced NIC-planar graphs,
where NIC stands for near-independent crossings.
Recently, Ding et al.~\cite{ZP2025} established a lower bound
of \(\lceil(7n-14)/3\rceil\) edges for maximal IC-plane graphs
on \(n\) vertices and \(\lceil(11n-18)/5\rceil\) edges
for maximal NIC-plane graphs on \(n\) vertices.
Both bounds are attained for infinitely many orders.
In related work, Wang et al.~\cite{GP2026} obtained sharp lower bounds for \(2\)-connected and \(3\)-connected maximal bipartite IC-plane graphs.

Recall that IC-plane and NIC-plane graphs restrict the number of endpoints shared by distinct crossings to zero and at most one, respectively, 
whereas a general \(1\)-plane graph allows up to three.
This leaves the natural intermediate restriction of at most two common endpoints.
Such drawings arise naturally, since Zhang~\cite{XZ2014} showed that every \(1\)-planar graph admits a \(1\)-planar drawing satisfying this restriction.
The same endpoint-overlap condition was considered by Chimani et al.~\cite{MC2024} for general simple drawings under the name NNIC-planarity.
Here we study saturation under this restriction within the class of \(1\)-planar drawings.
\begin{definition}\label{def:wic-plane}
A \(1\)-plane graph \(G\) is said to have
\emph{weakly independent crossings} (WIC) if
\[
|S_G(\alpha)\cap S_G(\beta)|\le2
\]
for every two distinct crossings \(\alpha,\beta\) of \(G\).
We call such a graph \emph{WIC-plane}.
An abstract graph admitting such a drawing
is called \emph{WIC-planar}.
\end{definition}
By Zhang's result~\cite{XZ2014}, WIC-planarity
is equivalent to \(1\)-planarity for abstract graphs.
However, a prescribed \(1\)-planar drawing need not satisfy the WIC-planarity.
For example, the extremal drawings constructed in \cite{YQ2025} contain two crossings with three common endpoints and hence are not WIC-plane.
We are interested in saturation within the class
of \(1\)-planar drawings with weakly independent crossings.
Equivalently, we study maximal WIC-plane graphs,
that is, WIC-plane graphs to which no missing edge
can be added while preserving
both \(1\)-planarity and the WIC-planarity.

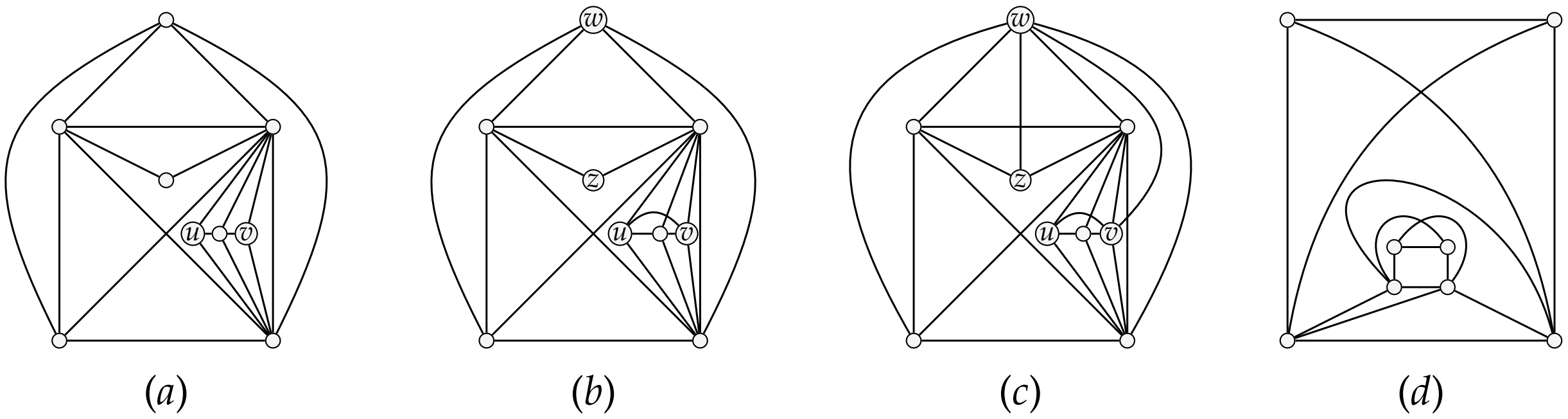
\begin{figure}[h!]
  \centering
\begin{tikzpicture}[scale=0.55]
	\begin{pgfonlayer}{nodelayer}
		\node [style=whitenode_tiny] (0) at (-10, 2) {};
		\node [style=whitenode_tiny] (1) at (-6, 2) {};
		\node [style=whitenode_tiny] (2) at (-6, -2) {};
		\node [style=whitenode_tiny] (3) at (-10, -2) {};
		\node [style=whitenode_tiny] (4) at (-8, 1) {};
		\node [style=whitenode_tiny] (5) at (-8, 4) {};
		\node [style=whitenode_tiny] (6) at (-7.5, 0) {{\scriptsize$u$}};
		\node [style=whitenode_tiny] (7) at (-7, 0) {};
		\node [style=whitenode_tiny] (8) at (-6.5, 0) {{\scriptsize$v$}};
		\node [style=whitenode_tiny] (9) at (-2, 2) {};
		\node [style=whitenode_tiny] (10) at (2, 2) {};
		\node [style=whitenode_tiny] (11) at (2, -2) {};
		\node [style=whitenode_tiny] (12) at (-2, -2) {};
		\node [style=whitenode_tiny] (13) at (0, 1) {{\scriptsize$z$}};
		\node [style=whitenode_tiny] (14) at (0, 4) {{\scriptsize$w$}};
		\node [style=whitenode_tiny] (15) at (0.5, 0) {{\scriptsize$u$}};
		\node [style=whitenode_tiny] (16) at (1.25, 0) {};
		\node [style=whitenode_tiny] (17) at (1.75, 0) {{\scriptsize$v$}};
		\node [style=whitenode_tiny] (18) at (6, 2) {};
		\node [style=whitenode_tiny] (19) at (10, 2) {};
		\node [style=whitenode_tiny] (20) at (10, -2) {};
		\node [style=whitenode_tiny] (21) at (6, -2) {};
		\node [style=whitenode_tiny] (22) at (8, 1) {{\scriptsize$z$}};
		\node [style=whitenode_tiny] (23) at (8, 4) {{\scriptsize$w$}};
		\node [style=whitenode_tiny] (24) at (8.5, 0) {{\scriptsize$u$}};
		\node [style=whitenode_tiny] (25) at (9.175, 0) {};
		\node [style=whitenode_tiny] (26) at (9.7, 0) {{\scriptsize$v$}};
		\node [style=none] (27) at (-8, -3) {$(a)$};
		\node [style=none] (28) at (0, -3) {$(b)$};
		\node [style=none] (29) at (8, -3) {$(c)$};
		\node [style=whitenode_tiny] (30) at (13, 4) {};
		\node [style=whitenode_tiny] (31) at (13, -2) {};
		\node [style=whitenode_tiny] (32) at (18, -2) {};
		\node [style=whitenode_tiny] (33) at (18, 4) {};
		\node [style=whitenode_tiny] (34) at (15, -0.25) {};
		\node [style=whitenode_tiny] (35) at (15, -1) {};
		\node [style=whitenode_tiny] (36) at (16, -0.25) {};
		\node [style=whitenode_tiny] (37) at (16, -1) {};
		\node [style=none] (38) at (15.5, -3) {$(d)$};
		\node [style=none] (39) at (20, 1) {};
	\end{pgfonlayer}
	\begin{pgfonlayer}{edgelayer}
		\draw [style=blackedge] (0) to (1);
		\draw [style=blackedge] (1) to (2);
		\draw [style=blackedge] (3) to (2);
		\draw [style=blackedge] (0) to (3);
		\draw [style=blackedge] (0) to (2);
		\draw [style=blackedge] (1) to (3);
		\draw [style=blackedge] (0) to (4);
		\draw [style=blackedge] (4) to (1);
		\draw [style=blackedge] (5) to (0);
		\draw [style=blackedge] (5) to (1);
		\draw [style=blackedge, bend right=45, looseness=1.50] (5) to (3);
		\draw [style=blackedge, bend left=45, looseness=1.50] (5) to (2);
		\draw [style=blackedge] (1) to (8);
		\draw [style=blackedge] (8) to (2);
		\draw [style=blackedge] (1) to (7);
		\draw [style=blackedge] (7) to (2);
		\draw [style=blackedge] (6) to (1);
		\draw [style=blackedge] (6) to (2);
		\draw [style=blackedge] (6) to (7);
		\draw [style=blackedge] (7) to (8);
		\draw [style=blackedge] (9) to (10);
		\draw [style=blackedge] (10) to (11);
		\draw [style=blackedge] (12) to (11);
		\draw [style=blackedge] (9) to (12);
		\draw [style=blackedge] (9) to (11);
		\draw [style=blackedge] (10) to (12);
		\draw [style=blackedge] (9) to (13);
		\draw [style=blackedge] (13) to (10);
		\draw [style=blackedge] (14) to (9);
		\draw [style=blackedge] (14) to (10);
		\draw [style=blackedge, bend right=45, looseness=1.50] (14) to (12);
		\draw [style=blackedge, bend left=45, looseness=1.50] (14) to (11);
		\draw [style=blackedge] (10) to (17);
		\draw [style=blackedge] (17) to (11);
		\draw [style=blackedge] (10) to (16);
		\draw [style=blackedge] (16) to (11);
		\draw [style=blackedge] (15) to (10);
		\draw [style=blackedge] (15) to (11);
		\draw [style=blackedge] (15) to (16);
		\draw [style=blackedge] (16) to (17);
		\draw [style=blackedge, bend left=45, looseness=1.25] (15) to (17);
		\draw [style=blackedge] (18) to (19);
		\draw [style=blackedge] (19) to (20);
		\draw [style=blackedge] (21) to (20);
		\draw [style=blackedge] (18) to (21);
		\draw [style=blackedge] (18) to (20);
		\draw [style=blackedge] (19) to (21);
		\draw [style=blackedge] (18) to (22);
		\draw [style=blackedge] (22) to (19);
		\draw [style=blackedge] (23) to (18);
		\draw [style=blackedge] (23) to (19);
		\draw [style=blackedge, in=120, out=-165, looseness=1.50]  (23) to (21);
		\draw [style=blackedge, in=60, out=-15, looseness=1.50]  (23) to (20);
		\draw [style=blackedge] (19) to (26);
		\draw [style=blackedge] (26) to (20);
		\draw [style=blackedge] (19) to (25);
		\draw [style=blackedge] (25) to (20);
		\draw [style=blackedge] (24) to (19);
		\draw [style=blackedge] (24) to (20);
		\draw [style=blackedge] (24) to (25);
		\draw [style=blackedge] (25) to (26);
		\draw [style=blackedge, bend left=45, looseness=1.25] (24) to (26);
		\draw [style=blackedge] (23) to (22);
		\draw [style=blackedge, in=-30, out=45, looseness=1.50] (26) to (23);
		\draw [style=blackedge] (30) to (33);
		\draw [style=blackedge] (33) to (32);
		\draw [style=blackedge] (31) to (32);
		\draw [style=blackedge] (30) to (31);
		\draw [style=blackedge, bend left] (30) to (32);
		\draw [style=blackedge, bend right] (33) to (31);
		\draw [style=blackedge] (35) to (31);
		\draw [style=blackedge] (37) to (32);
		\draw [style=blackedge] (35) to (37);
		\draw [style=blackedge] (34) to (35);
		\draw [style=blackedge] (34) to (36);
		\draw [style=blackedge] (36) to (37);
		\draw [style=blackedge, bend right=90, looseness=2.50] (36) to (35);
		\draw [style=blackedge, bend left=90, looseness=2.50] (34) to (37);
		\draw [style=blackedge, in=105, out=135, looseness=3.00] (35) to (32);
		\draw [style=blackedge] (37) to (31);
	\end{pgfonlayer}
\end{tikzpicture}
\caption{Examples illustrating relations among maximal IC-plane,
maximal NIC-plane, and maximal WIC-plane graphs.}
\label{fig:four-types-graphs}
\end{figure}

By definition, the drawing classes satisfy
\(
\text{IC-plane}
\subset\text{NIC-plane}
\subset\text{WIC-plane}
\subset\text{\(1\)-plane}.
\)
However, these inclusions do not in general extend
to the corresponding maximal classes.
Indeed, an edge addition may preserve \(1\)-planarity
while violating the WIC condition.
The distinction between maximality under different
crossing restrictions is illustrated in
Figure~\ref{fig:four-types-graphs}.
The drawing in Figure~\ref{fig:four-types-graphs}(a)
is maximal IC-plane but not maximal NIC-plane:
adding \(uv\) yields the maximal NIC-plane graph in (b).
The latter is not maximal WIC-plane,
since adding \(wz\) and \(wv\) yields
the WIC-plane graph in (c).
Nevertheless, the drawing in (d)
is maximal in all three classes.
Thus the inclusions between the drawing classes
alone do not imply that a lower bound for one
maximal class also holds for another.
The saturation problem for WIC-plane graphs
therefore requires a separate analysis.

Our main result gives a sharp linear lower bound
on the size of maximal WIC-plane graphs.

\begin{theorem}\label{thm:lower-bound}
Let \(G\) be a maximal WIC-plane graph
on \(n\ge3\) vertices. Then
\[
e(G)\ge\frac{11}{5}n-\frac{18}{5}.
\]
Moreover, equality can hold only if
\(n\equiv3\pmod5\).
For every such \(n\ge3\), there exists a maximal
WIC-plane graph on \(n\) vertices attaining this bound.
\end{theorem}

Interestingly, maximal NIC-plane and maximal WIC-plane
graphs have the same sharp linear lower bound,
although the two classes are distinct.
We obtain this bound by a method different from that
of Ding et al.~\cite{ZP2025} for maximal NIC-plane graphs.
In contrast, imposing the WIC condition on
\(1\)-planar drawings can decrease the minimum size
of a saturated drawing.
Indeed, for every \(n\ge8\) with \(n\equiv3\pmod5\),
our extremal constructions have fewer edges than
any maximal \(1\)-plane graph of the same order.

Together with the results of
Huang et al.~\cite{YQ2025}
and Ding et al.~\cite{ZP2025},
Theorem~\ref{thm:lower-bound}
completes the determination of sharp linear
lower bounds at all four levels of permitted
endpoint overlap between distinct crossing pairs.
Table~\ref{tab:density-summary} summarizes
the relevant edge bounds, distinguishing between
maximal drawings and maximal abstract graphs.
The upper bound \(4n-8\) is also sharp for WIC-plane graphs;
see Section~\ref{sec:concluding-remarks}.

\begin{table}[htbp]
\centering
\caption{Sharp edge bounds for the indicated classes
(\(n\ge5\)).
Sharpness does not imply attainment at every order.}
\label{tab:density-summary}
\small
\renewcommand{\arraystretch}{1.2}
\setlength{\tabcolsep}{5pt}
\begin{tabular*}{\textwidth}
{@{\extracolsep{\fill}}lll@{}}
\toprule
\textbf{Class}
& \textbf{Edge bound}
& \textbf{Reference}\\
\midrule

\multicolumn{3}{c}{\emph{Upper bounds}}\\
\midrule

IC-planar
& \(\frac{13}{4}n-6\)
& \cite{XZ2013}\\

NIC-planar
& \(\frac{18}{5}(n-2)\)
& \cite{XZ2014,CB2017}\\

\(1\)-planar
& \(4n-8\)
& \cite{RB1984,JP1997,IF2007}\\

WIC-plane
& \(4n-8\)
& Section~\ref{sec:concluding-remarks}\\

\midrule
\multicolumn{3}{c}
{\emph{Lower bounds for graphs maximal with respect to a fixed drawing}}\\
\midrule

maximal IC-plane
& \(\left\lceil\frac{7}{3}n-\frac{14}{3}\right\rceil\)
& \cite{ZP2025}\\

maximal NIC-plane
& \(\left\lceil\frac{11}{5}n-\frac{18}{5}\right\rceil\)
& \cite{ZP2025}\\

maximal WIC-plane
& \(\left\lceil\frac{11}{5}n-\frac{18}{5}\right\rceil\)
& Theorem~\ref{thm:lower-bound}\\

maximal \(1\)-plane
& \(\left\lceil\frac{7}{3}n\right\rceil-3\)
& \cite{YQ2025}\\

\midrule
\multicolumn{3}{c}
{\emph{Lower bounds for graphs maximal in the corresponding abstract class}}\\
\midrule

maximal IC-planar
& \(3n-5\)
& \cite{BB2017,ZD2021}\\

maximal NIC-planar
& \(\frac{16}{5}(n-2)\)
& \cite{CB2017}\\

\bottomrule
\end{tabular*}
\end{table}

The key ingredient of our proof is a spanning plane
subgraph admitting a \(K_3\)-extension sequence.
Let \(G\) be a maximal WIC-plane graph with
\(n\ge3\) vertices and \(c\) crossings.
By deleting one suitably chosen edge from each
crossing pair, we obtain a spanning plane subgraph
\(G_{sp}\).
We show that \(G_{sp}\) can be constructed from
any of its triangles by successive \(K_3\)-extensions,
each adding one vertex and at least two edges.
Consequently, \(e(G)-c=e(G_{sp})\ge2n-3\).
A facial counting argument applied to the planarization
of \(G\) yields \(e(G)\ge3n-6-4c\).
Eliminating \(c\) from these inequalities gives
the desired lower bound.

The remainder of the paper is organized as follows.
Section~\ref{sec:terminology} introduces
the terminology and notation.
Section~\ref{sec:facial-structure} establishes the facial properties of maximal WIC-plane graphs needed in the proof.
Section~\ref{sec:plane-subgraph} constructs a spanning plane subgraph \(G_{sp}\) of a maximal WIC-plane graph \(G\).
Section~\ref{sec:triangle-connectivity} establishes
a \(K_3\)-extension sequence for \(G_{sp}\)
and derives the corresponding edge bound.
Section~\ref{sec:main-proof} completes the proof of
Theorem~\ref{thm:lower-bound}, including the extremal
construction.
Finally, Section~\ref{sec:concluding-remarks}
discusses the upper bound and maximality
of the underlying abstract graphs.

\section{Terminology and definitions}
\label{sec:terminology}

We use standard graph-theoretic terminology
and notation; see \cite{JA2008}
for terms not defined here.

For a graph \(G\), let \(V(G)\) and \(E(G)\) denote its
vertex and edge sets, respectively. We write
\(n(G)=|V(G)|\) and \(e(G)=|E(G)|\) for its order and size.
For \(v\in V(G)\), let $N_G(v)=\{u\in V(G):uv\in E(G)\}$.
For \(S\subseteq V(G)\), let \(G[S]\) denote the subgraph
induced by \(S\), and write $G-S=G[V(G)\setminus S]$.
For \(A\subseteq E(G)\), let \(G-A\) denote the spanning
subgraph obtained from \(G\) by deleting the edges in \(A\).
For \(v\in V(G)\) and \(e\in E(G)\), we write \(G-v\) and \(G-e\) for \(G-\{v\}\) and \(G-\{e\}\), respectively.
A cycle of \(G\) of length \(k\ge3\) is denoted by
\(C=v_1v_2\cdots v_kv_1\), where
\(v_1,\ldots,v_k\) are pairwise distinct and
\(v_iv_{i+1}\in E(G)\) for \(1\le i\le k\), with
\(v_{k+1}=v_1\).

A \emph{plane graph} is a planar graph together with a fixed
crossing-free drawing in the plane. 
The \emph{faces} of a plane graph $G$ are the connected components of \(\mathbb{R}^{2}\setminus G\).
For a face \(F\) of \(G\), its \emph{boundary}, denoted by \(\partial(F)\), is represented by a collection of closed boundary walks, 
which may repeat vertices or edges.
The \emph{degree} of \(F\), denoted by $|F|$, is the total number of edge-occurrences in these walks, counted with multiplicity.

Let \(G\) be a \(1\)-plane graph, and let \(\crn(G)\) denote the
number of crossings in its fixed drawing. An edge of \(G\) is
\emph{crossed} if it is crossed by another edge, and
\emph{uncrossed} otherwise. If the edges \(uv\) and \(xy\)
cross at \(\alpha\), then \(\alpha\) is a \emph{crossing} of
\(G\), and $S(\alpha)=\{u,v,x,y\}$ 
is its \emph{endpoint set}. The four subarcs joining \(\alpha\)
to \(u,v,x,y\) are the \emph{half-edges} incident with
\(\alpha\).

The \emph{planarization} of \(G\), denoted by \(G^\times\),
is the plane graph obtained by replacing each crossing with a
new vertex and subdividing the two crossing edges at that point.
The vertices of \(G^\times\) corresponding to vertices of \(G\)
are called \emph{true vertices}, and the new vertices
corresponding to crossings are called \emph{false vertices}.
We identify each crossing \(\alpha\) with its corresponding
false vertex in \(G^\times\). Thus, if \(uv\) and \(xy\) cross
at \(\alpha\) in $G$, they are represented in \(G^\times\) by the paths
\(u\alpha v\) and \(x\alpha y\), respectively, and $N_{G^\times}(\alpha)=S(\alpha)$.
A face of \(G^\times\) is \emph{true} if its boundary contains no false vertex, and
\emph{false} otherwise. A face of degree \(k\) is called a
\emph{\(k\)-face}. A \emph{false triangular face} is a
\(3\)-face whose boundary contains two true vertices and one
false vertex. 
In this paper, every subgraph of a drawn graph is regarded as having the
drawing inherited from the original drawing, unless stated
otherwise.

\section{Facial structure of maximal WIC-plane graphs}
\label{sec:facial-structure}

Throughout this section, let \(G\) be a maximal
WIC-plane graph with \(n(G)\ge3\).
We establish the facial properties needed
for the construction of a spanning plane
subgraph of $G$ and the subsequent edge estimates.
We begin with two consequences of maximality.

\begin{lemma}\label{lem:basic-maximality}
Any two distinct true vertices on the boundary
of the same face of $G^\times$ are adjacent in $G$.
Moreover, the four endpoints of every crossing of $G$
induce a copy of \(K_4\).
\end{lemma}

\begin{proof}
Suppose that two distinct true vertices \(u,v\)
on the boundary of a face \(F\) are nonadjacent in \(G\).
Then we can add the edge \(uv\) with its interior contained in \(F\).
This introduces no crossing and preserves the WIC-planarity, contradicting the maximality of \(G\).

For the second assertion, let \(\alpha\) be the crossing of the edges
\(u_1u_3\) and \(u_2u_4\), with the half-edges
\(\alpha u_1,\alpha u_2,\alpha u_3,\alpha u_4\)
occurring in this cyclic order around \(\alpha\).
For \(i=1,\ldots,4\), with \(u_5=u_1\),
the half-edges \(\alpha u_i\) and \(\alpha u_{i+1}\)
are consecutive in this order and hence lie
on the boundary of a common face of \(G^\times\).
The first assertion therefore gives
\(u_i u_{i+1}\in E(G)\).
Together with the two crossing edges, these four edges
show that \(G[\{u_1,u_2,u_3,u_4\}]\cong K_4\).
\end{proof}

The second assertion of
Lemma~\ref{lem:basic-maximality}
leads to the following definition,
which will be used to construct
a spanning plane subgraph of \(G\)
in Section~\ref{sec:plane-subgraph}.

\begin{figure}[h!]
  \centering
\begin{tikzpicture}[scale=0.5]
	\begin{pgfonlayer}{nodelayer}
		\node [style=whitenode] (0) at (-3, 3) {$u_{1}$};
		\node [style=whitenode] (1) at (2, 3) {$u_{2}$};
		\node [style=whitenode] (2) at (-3, -2) {$u_{4}$};
		\node [style=whitenode] (3) at (2, -2) {$u_{3}$};
		\node [style=none] (4) at (-0.5, 2) {};
		\node [style=none] (5) at (1.2, 0.5) {};
		\node [style=none] (6) at (-2, 0.5) {};
		\node [style=none] (7) at (-0.5, -1) {};
		\node [style=none] (8) at (-4, 0.5) {};
		\node [style=none] (9) at (0.2, 0.5) {$\alpha$};
	\end{pgfonlayer}
	\begin{pgfonlayer}{edgelayer}
		\draw [style=blackthick] (0) to (1);
		\draw [style=blackthick] (1) to (3);
		\draw [style=blackthick] (0) to (2);
		\draw [style=blackthick] (2) to (3);
		\draw [style=blackthick] (0) to (3);
		\draw [style=blackthick] (1) to (2);
	\end{pgfonlayer}
\end{tikzpicture}
\caption{A kite \(K(\alpha)\) with diagonals
\(u_1u_3\) and \(u_2u_4\), and kite edges
\(u_1u_2\), \(u_2u_3\), \(u_3u_4\),
and \(u_4u_1\).}
\label{fig:kite}
\end{figure}
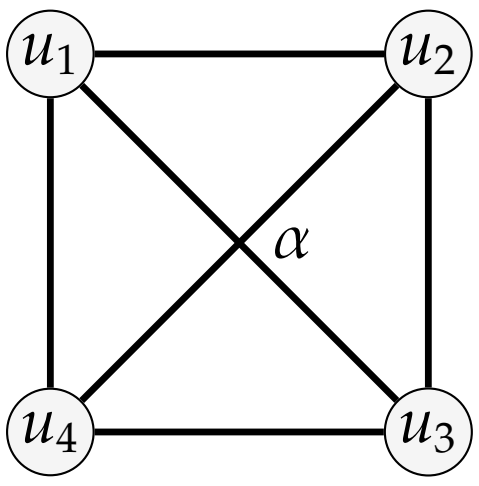

\begin{definition}[Kite]\label{def:kite}
Let \(\alpha\) be the crossing of the edges
\(u_1u_3\) and \(u_2u_4\) in \(G\), and let
\(K(\alpha)=G[\{u_1,u_2,u_3,u_4\}]\).
By Lemma~\ref{lem:basic-maximality},
\(K(\alpha)\cong K_4\).
The subgraph \(K(\alpha)\), with the drawing inherited
from \(G\), is called the \emph{kite}
associated with \(\alpha\).
The edges \(u_1u_3\) and \(u_2u_4\)
are its \textbf{diagonals},
and the remaining four edges are its
\textbf{kite edges};
see Figure~\ref{fig:kite}.
\end{definition}

Since every good drawing of \(K_4\) has at most one crossing~\cite{BM2013}, \(\alpha\) is the unique crossing of the kite \(K(\alpha)\).
However, a kite edge of \(K(\alpha)\) may still be crossed in \(G\) by an edge not in \(K(\alpha)\).  
This possibility is illustrated in Figure~\ref{fig:private-diagonal} and discussed further in Section~\ref{sec:plane-subgraph}.

We next show that \(G^\times\) is \(2\)-connected.
The following standard fact will then imply that every face of \(G^\times\) is bounded by a cycle.

\begin{lemma}[{\cite[p.~99]{RD2010}}]
\label{lem:faces-bounded-by-cycles}
Every face of a \(2\)-connected plane graph
is bounded by a cycle.
\end{lemma}

\begin{lemma}\label{lem:connectivity}
The planarization \(G^\times\) is \(2\)-connected.
Consequently, every face of \(G^\times\)
is bounded by a cycle.
\end{lemma}

\begin{proof}
We first show that \(G^\times\) is connected.
Suppose that \(G^\times\) is disconnected. 
Then some face \(F\) of \(G^\times\) has vertices from two distinct components on its boundary.
Since every false vertex has four true neighbors, any boundary walk through a false vertex also contains a true vertex in the same component.
Thus we may choose true vertices \(x,y\) on \(\partial(F)\) belonging to distinct components of \(G^\times\).
By Lemma~\ref{lem:basic-maximality}, \(xy\in E(G)\).
However, the path representing \(xy\) in \(G^\times\) joins these two components, a contradiction.

We next show that \(G^\times\) has no cut vertex.
Suppose that \(z\) is a cut vertex, and first assume that \(z\) is true.
Since \(G^\times\) is connected, every component
of \(G^\times-z\) contains a neighbor of \(z\).
Thus, in the cyclic order around \(z\), there are
two consecutive edges \(za,zb\) whose other endpoints
lie in distinct components \(C_1,C_2\)
of \(G^\times-z\), respectively.
Let \(F\) be the face whose boundary walk contains
the subwalk \(azb\).
Follow this boundary walk from \(z\) in the two
directions through \(a\) and \(b\), and let \(x,y\)
be the first true vertices other than \(z\)
encountered, respectively.
If \(a\) is true, then \(x=a\).
Otherwise, \(a\) is a false vertex with four distinct true neighbors.
Hence the boundary walk leaves \(a\) along an edge other than \(az\), reaching a true vertex distinct from \(z\).
The same argument applies to \(b\) and \(y\).
Consequently, the boundary segments from \(a\) to \(x\) and from \(b\)
to \(y\) avoid \(z\), giving \(x\in V(C_1)\) and \(y\in V(C_2)\).
Figure~\ref{fig:true-cut-vertex} illustrates the case where \(a\) is false and \(y=b\).
Now \(x,y\) lie on \(\partial(F)\),
so Lemma~\ref{lem:basic-maximality} gives \(xy\in E(G)\).
The path representing \(xy\) in \(G^\times\)
has no true internal vertex.
Since \(z\) is true and distinct from \(x,y\),
this path avoids \(z\) and joins \(C_1\) to \(C_2\)
in \(G^\times-z\), a contradiction.

\begin{figure}[h!]
  \centering
\begin{tikzpicture}[scale=0.6]
	\begin{pgfonlayer}{nodelayer}
		\node [style=whitenode] (0) at (-5, 0) {$z$};
		\node [style=whitenode] (1) at (1.5, 2.5) {};
		\node [style=whitenode] (2) at (1, -3) {$b$};
		\node [style=whitenode] (3) at (-0.75, 2.5) {};
		\node [style=whitenode] (4) at (1.5, 1.5) {$x$};
		\node [style=none] (7) at (0.4, 2.575) {$a$};
		\node [style=none] (8) at (-2, 2) {};
		\node [style=none] (9) at (3.25, 2) {};
		\node [style=none] (10) at (-2, -2.75) {};
		\node [style=none] (11) at (3.25, -2.75) {};
		\node [style=none] (12) at (1, 1.375) {};
		\node [style=none] (13) at (0.25, 1.75) {};
		\node [style=none] (14) at (-4.5, 0) {};
		\node [style=none] (15) at (0.5, -2.5) {};
		\node [style=none] (16) at (-0.25, -0.25) {\color{blue}$F$};
		\node [style=none] (17) at (0.3, 2.05) {};
		\node [style=none] (18) at (2.5, 2) {\color{blue} $C_1$};
		\node [style=none] (19) at (2.25, -3) {\color{blue}$C_2$};
	\end{pgfonlayer}
	\begin{pgfonlayer}{edgelayer}
\fill[gray!20, even odd rule] (8.center) [bend left=90]  to (9.center) [bend left=90] to (8.center);
\fill[gray!20, even odd rule] (10.center) [bend left=90]  to (11.center) [bend left=90] to (10.center);
\fill[blue!20, even odd rule] (4.center)  to (17.center)  to (0.center)to (2.center);
		\draw [style=blackthick] (0) to (1);
		\draw [style=blackthick] (0) to (2);
		\draw [style=blackthick] (3) to (4);
		\draw [style=blackthick, bend left=90] (8.center) to (9.center);
		\draw [style=blackthick, bend left=90] (10.center) to (11.center);
		\draw [style=blackthick, bend right=90] (8.center) to (9.center);
		\draw [style=blackthick, bend right=90] (10.center) to (11.center);
		\draw [thick, dashed, red] (4) to (2);
	\end{pgfonlayer}
\end{tikzpicture}
\caption{The true cut-vertex case with \(a\) false and \(y=b\).}
\label{fig:true-cut-vertex}
\end{figure}
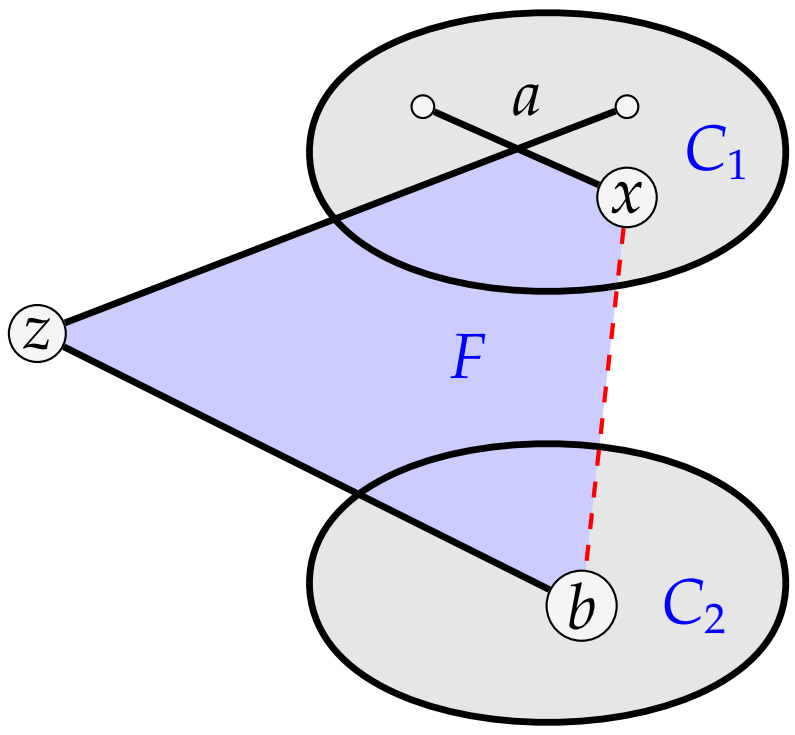

It remains to consider the case where \(z\) is false. 
Its four neighbors are the vertices of the associated kite $K(z)$.
The four kite edges of $K(z)$ form a cycle in \(G\).
Since none is involved in the crossing \(z\), their corresponding paths in \(G^\times-z\) form a connected subgraph containing all four neighbors of \(z\).
Hence these neighbors lie in the same component of \(G^\times-z\).
Since \(G^\times\) is connected, every component of \(G^\times-z\) contains a neighbor of \(z\). 
Hence \(G^\times-z\) is connected, again a contradiction. 
 
Thus \(G^\times\) is connected and has no cut vertex.
Since \(n(G^\times)\ge n(G)\ge3\), it is \(2\)-connected. 
Lemma~\ref{lem:faces-bounded-by-cycles} therefore implies
that every face of \(G^\times\) is bounded by a cycle.
\end{proof}

For a face \(F\) of \(G^\times\), let \(T(F)\) be
the set of true vertices on \(\partial(F)\),
and let \(t(F)=|T(F)|\).
Two distinct vertices \(u,v\in T(F)\) are \emph{consecutive}
if \(\partial(F)\) contains either the edge \(uv\)
or a subpath \(u\alpha v\), where \(\alpha\) is a false vertex of \(G^\times\).

The next lemma bounds the number of true
vertices on the boundary of each face of $G^\times$.

\begin{lemma}\label{lem:true-false}
Every face $F$ of $G^\times$ satisfies $2\le t(F)\le4$.
\end{lemma}
\begin{proof}
By Lemma~\ref{lem:connectivity},
\(\partial(F)\) is a cycle.
Since \(G^\times\) is simple,
this cycle has length at least three.
Moreover, by \(1\)-planarity, no two false vertices
are adjacent in \(G^\times\).
Thus the number of false vertices on \(\partial(F)\)
does not exceed the number of true vertices, and hence
\(
t(F)\ge\left\lceil\frac{|F|}{2}\right\rceil\ge2.
\)

Suppose that \(t(F)\ge5\), and choose
five distinct true vertices \(v_1,\ldots,v_5\)
in cyclic order along \(\partial(F)\).
By Lemma~\ref{lem:basic-maximality},
\(v_1v_4\), \(v_2v_5\), and \(v_3v_5\)
are edges of \(G\).
Since \(F\) is a face of \(G^\times\),
these edges are drawn outside \(F\).
The endpoints of \(v_1v_4\) alternate along \(\partial(F)\)  with those of each of \(v_2v_5\) and \(v_3v_5\).
The Jordan curve theorem therefore implies that \(v_1v_4\) crosses both \(v_2v_5\) and \(v_3v_5\), contradicting \(1\)-planarity.
Hence \(t(F)\le4\).
\end{proof}

We conclude this section by considering faces with four true boundary vertices.

\begin{lemma}\label{lem:four-true-kite}
If \(F\) is a face of \(G^\times\) with \(t(F)=4\), then \(T(F)\) induces a unique kite of \(G\).
\end{lemma}

\begin{proof}
By Lemma~\ref{lem:connectivity}, \(\partial(F)\) is a cycle.
Label its four true vertices \(u_1,u_2,u_3,u_4\) in cyclic order along \(\partial(F)\).
Lemma~\ref{lem:basic-maximality} gives \(G[T(F)]\cong K_4\), so \(u_1u_3\) and \(u_2u_4\) are edges of \(G\).
Since \(F\) is a face of \(G^\times\), both edges are drawn outside \(F\).
Their endpoints alternate along \(\partial(F)\), so the Jordan curve theorem implies that they cross at a point \(\alpha\).
Thus \(G[T(F)]=K(\alpha)\).
Any other crossing with endpoint set \(T(F)\) would share all four endpoints with \(\alpha\), contradicting the WIC-planarity.
Hence \(\alpha\), and therefore its associated kite, is unique.
\end{proof}

\section{A Spanning plane subgraph}
\label{sec:plane-subgraph}

Throughout this section, let \(G\) be a maximal WIC-plane
graph with \(n(G)\ge3\).
We construct a spanning plane subgraph \(G_{sp}\) of \(G\)
by deleting one diagonal from each kite while preserving
all kite edges.

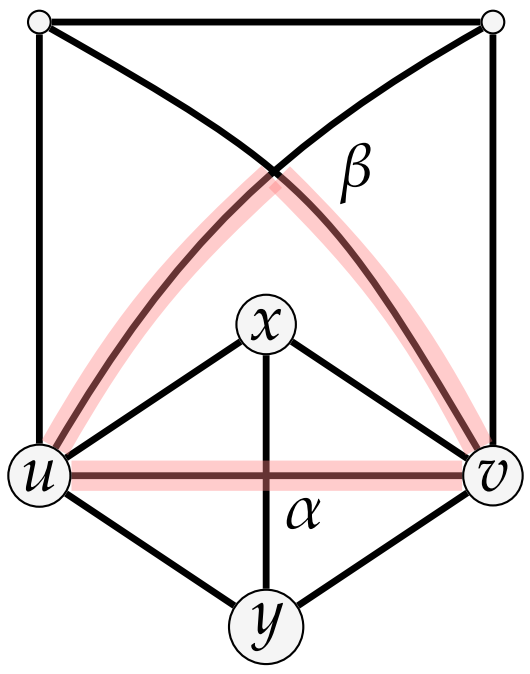
\begin{figure}[h!]
  \centering
\begin{tikzpicture}[scale=0.5]
	\begin{pgfonlayer}{nodelayer}
		\node [style=whitenode] (0) at (-3, 3) {};
		\node [style=whitenode] (1) at (3, 3) {};
		\node [style=whitenode] (2) at (-3, -3) {$u$};
		\node [style=whitenode] (3) at (3, -3) {$v$};
		\node [style=whitenode] (4) at (0, -1) {$x$};
		\node [style=whitenode] (5) at (0, -5) {$y$};
		\node [style=none] (6) at (1.2, 1) {$\beta$};
		\node [style=none] (7) at (0.5, -3.5) {$\alpha$};
		\node [style=none] (8) at (0.125, 1) {};
	\end{pgfonlayer}
	\begin{pgfonlayer}{edgelayer}
		\draw [style=blackthick] (0) to (1);
		\draw [style=blackthick] (1) to (3);
		\draw [style=blackthick] (2) to (3);
		\draw [style=blackthick] (0) to (2);
		\draw [style=blackthick, bend left=15] (2) to (1);
		\draw [style=blackthick, bend left=15, looseness=1.25] (0) to (3);
		\draw [style=blackthick] (2) to (4);
		\draw [style=blackthick] (4) to (3);
		\draw [style=blackthick] (3) to (5);
		\draw [style=blackthick] (2) to (5);
		\draw [style=blackthick] (4) to (5);
\draw[line width=2mm,red!50,opacity=0.4] (2) [bend left=9] to (8);
\draw[line width=2mm,red!50,opacity=0.4] (8) [bend left=9] to (3) ;
\draw[line width=2mm,red!50,opacity=0.4]  (3) to (2);
	\end{pgfonlayer}
\end{tikzpicture}
 \caption{\(uv\) is a diagonal of \(K(\alpha)\)
and a kite edge of \(K(\beta)\).}
\label{fig:private-diagonal}
\end{figure}

We also use the terminology of Definition~\ref{def:kite}
for arbitrary \(1\)-plane graphs:
whenever the four endpoints of a crossing induce
a copy of \(K_4\), this subgraph, with its inherited
drawing, is called a \emph{kite}.
By \(1\)-planarity, an edge is a diagonal of at most
one kite, although it may be a kite edge of other kites.
A diagonal is called \emph{shared} if it is a kite edge
of another kite, and \emph{private} if it is not an edge
of any other kite.
For example, \(uv\) in Figure~\ref{fig:private-diagonal}
is a shared diagonal of \(K(\alpha)\), since it is
a kite edge of \(K(\beta)\).
The following lemma holds for arbitrary \(1\)-plane graphs
and guarantees that a private diagonal can be chosen
from each kite.

\begin{lemma}\label{lem:private-diagonal}
Every kite in a \(1\)-plane graph \(H\)
has a private diagonal.
\end{lemma}

\begin{proof}
Let \(K(\alpha)\) be a kite of \(H\) with diagonals
\(uv\) and \(xy\).
Suppose that both diagonals of \(K(\alpha)\) are shared.
Then \(uv\) and \(xy\) are kite edges of \(K(\beta)\)
and \(K(\gamma)\), respectively, where \(\beta,\gamma\ne\alpha\).
Any kite containing both \(uv\) and \(xy\) has vertex set
\(\{u,v,x,y\}\) and hence coincides with \(K(\alpha)\).
Therefore, \(K(\beta)\) and \(K(\gamma)\) are distinct.

Since \(uv\) is a kite edge of \(K(\beta)\), the half-edges \(u\beta\) and \(v\beta\) lie on distinct diagonals of \(K(\beta)\).
By \(1\)-planarity, the four half-edges
\(u\alpha,\alpha v,v\beta,\beta u\)
form a simple closed curve
\(\mathcal C=u\alpha v\beta u\).
By \(1\)-planarity, \(xy\) crosses the simple closed curve \(\mathcal C=u\alpha v\beta u\) exactly once, at \(\alpha\).
Hence \(x\) and \(y\) lie on opposite sides of \(\mathcal C\); see Figure~\ref{fig:private-diagonal}.

Since \(K(\gamma)\) and \(K(\alpha)\) are distinct copies of \(K_4\) in \(H\), there is a vertex \(w\in V(K(\gamma))\setminus\{u,v,x,y\}\).
Then \(P=xwy\) is an \(x\)-\(y\) path in \(K(\gamma)\) avoiding \(u,v\).
Since neither edge of \(P\) is involved in the crossings \(\alpha\) or \(\beta\), the good-drawing assumptions ensure that \(P\) avoids both crossing points.
The Jordan curve theorem therefore forces \(P\) to cross a half-edge of \(\mathcal C\), contradicting \(1\)-planarity.
Hence \(K(\alpha)\) has a private diagonal.
\end{proof}

By Lemma~\ref{lem:private-diagonal}, every kite of \(G\) has a private diagonal.
We use this fact to construct a spanning plane subgraph of \(G\).

\begin{definition}[The spanning plane subgraph \(G_{sp}\)]
\label{def:plane-subgraph}
For each crossing \(\alpha\) of \(G\), choose a private
diagonal \(d_\alpha\) of \(K(\alpha)\).
Let \(\mathcal D=\{d_\alpha:\alpha\text{ is a crossing of }G\}\)
and \(G_{sp}=G-\mathcal D\).
Since exactly one edge of each crossing pair is deleted
and all vertices are preserved, \(G_{sp}\) is a spanning
plane subgraph of \(G\).
\end{definition}

\begin{figure}[h!]
  \centering
\begin{tikzpicture}[scale=0.5]
	\begin{pgfonlayer}{nodelayer}
		\node [style=whitenode] (0) at (-10, 5) {$a$};
		\node [style=whitenode] (1) at (-4, 5) {$b$};
		\node [style=whitenode] (2) at (-4, -1) {$c$};
		\node [style=whitenode] (3) at (-10, -1) {$d$};
		\node [style=whitenode] (4) at (-7, 0) {$x$};
		\node [style=whitenode] (5) at (-7, -3) {$y$};
		\node [style=whitenode] (6) at (-8, 0.75) {$w$};
		\node [style=whitenode] (7) at (-6, 0.75) {$z$};
		\node [style=whitenode] (8) at (4, 5) {$a$};
		\node [style=whitenode] (9) at (10, 5) {$b$};
		\node [style=whitenode] (10) at (10, -1) {$c$};
		\node [style=whitenode] (11) at (4, -1) {$d$};
		\node [style=whitenode] (12) at (7, 0) {$x$};
		\node [style=whitenode] (13) at (7, -3) {$y$};
		\node [style=whitenode] (14) at (6, 0.75) {$w$};
		\node [style=whitenode] (15) at (8, 0.75) {$z$};
		\node [style=none] (16) at (-7, -4) {$G$};
		\node [style=none] (17) at (7, -4) {$G_{sp}$};
		\node [style=none] (18) at (-7, 3.5) {$\alpha$};
		\node [style=none] (19) at (-7, 1.75) {$\beta$};
		\node [style=none] (20) at (-6.575, -1.425) {$\gamma$};
	\end{pgfonlayer}
	\begin{pgfonlayer}{edgelayer}
		\draw [style=blackthick] (0) to (1);
		\draw [style=blackthick] (1) to (2);
		\draw [style=blackthick] (2) to (3);
		\draw [style=blackthick] (3) to (0);
		\draw [style=blackthick, bend left, looseness=1.25] (0) to (2);
		\draw [style=blackthick, bend right, looseness=1.25] (1) to (3);
		\draw [style=blackthick] (4) to (5);
		\draw [style=blackthick] (4) to (3);
		\draw [style=blackthick] (4) to (2);
		\draw [style=blackthick] (3) to (5);
		\draw [style=blackthick] (2) to (5);
		\draw [style=blackthick, bend right=60, looseness=1.50] (0) to (5);
		\draw [style=blackthick, bend right=60, looseness=1.50] (5) to (1);
		\draw [style=blackthick] (6) to (7);
		\draw [style=blackthick] (6) to (4);
		\draw [style=blackthick] (7) to (4);
		\draw [style=blackthick] (6) to (3);
		\draw [style=blackthick] (7) to (2);
		\draw [style=blackthick, bend right=45, looseness=1.50] (7) to (3);
		\draw [style=blackthick, bend left=45, looseness=1.50] (6) to (2);
		\draw [style=blackthick] (8) to (9);
		\draw [style=blackthick] (9) to (10);
		\draw [style=blackthick] (10) to (11);
		\draw [style=blackthick] (11) to (8);
		\draw [style=blackthick, bend right, looseness=1.25] (9) to (11);
		\draw [style=blackthick] (12) to (11);
		\draw [style=blackthick] (12) to (10);
		\draw [style=blackthick] (11) to (13);
		\draw [style=blackthick] (10) to (13);
		\draw [style=blackthick, bend right=60, looseness=1.50] (8) to (13);
		\draw [style=blackthick, bend right=60, looseness=1.50] (13) to (9);
		\draw [style=blackthick] (14) to (15);
		\draw [style=blackthick] (14) to (12);
		\draw [style=blackthick] (15) to (12);
		\draw [style=blackthick] (14) to (11);
		\draw [style=blackthick] (15) to (10);
		\draw [style=blackthick, bend right=45, looseness=1.50] (15) to (11);
	\end{pgfonlayer}
\end{tikzpicture}
\caption{Construction of \(G_{sp}\) by deleting the private
diagonals \(ac,cw,xy\) from \(G\).}
\label{fig:plane-subgraph}
\end{figure}
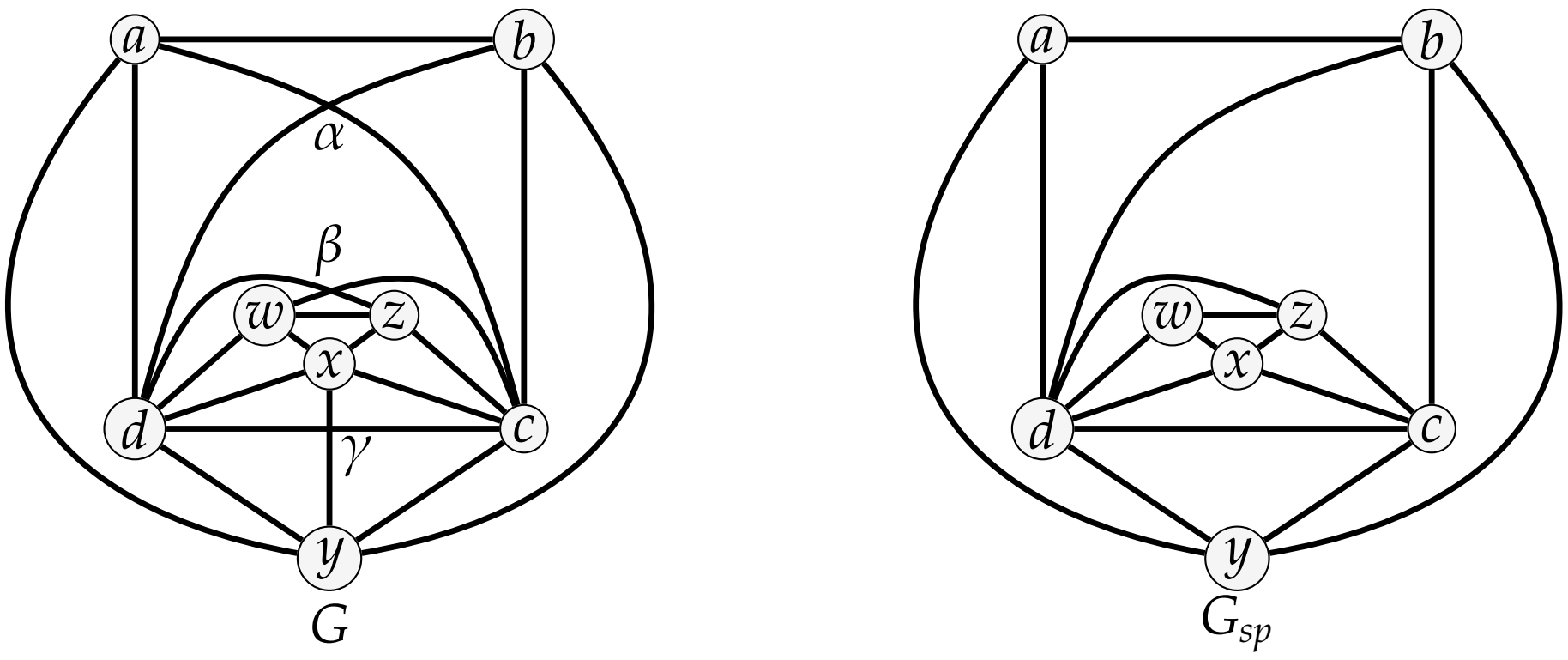

The selected diagonals are pairwise distinct,
since each belongs to only one kite of \(G\).
Let \(c=\crn(G)\). We therefore have \(n(G_{sp})=n(G)\)
and \(e(G_{sp})=e(G)-c\).
For each crossing \(\alpha\), let
\(D_\alpha=K(\alpha)-d_\alpha\).
Since every selected diagonal is private,
\(E(K(\alpha))\cap\mathcal D=\{d_\alpha\}\).
Consequently, all kite edges are preserved in \(G_{sp}\),
and each \(D_\alpha\) is a subgraph of \(G_{sp}\)
isomorphic to \(K_4\) minus one edge.
Figure~\ref{fig:plane-subgraph} illustrates the construction
with \(\mathcal D=\{ac,cw,xy\}\).

For each face \(F\) of \(G^\times\), let \(B(F)\) denote the set of edges of \(G\) joining consecutive true vertices on \(\partial(F)\).
Lemma~\ref{lem:basic-maximality} ensures that every such pair of vertices is adjacent in \(G\).
The following lemma shows that all these edges are preserved in \(G_{sp}\).

\begin{lemma}\label{lem:retained-boundary-pairs}
For every face \(F\) of \(G^\times\),
\(B(F)\subseteq E(G_{sp})\).
\end{lemma}

\begin{proof}
Let \(uv\in B(F)\).
If \(\partial(F)\) contains the edge \(uv\), then
\(uv\) is uncrossed in \(G\) and hence preserved
in \(G_{sp}\).
Otherwise, by the definition of consecutive true vertices,
\(\partial(F)\) contains a subpath \(u\alpha v\)
for some false vertex \(\alpha\).
The half-edges \(\alpha u\) and \(\alpha v\) are
consecutive in the cyclic order around \(\alpha\),
so \(uv\) is a kite edge of \(K(\alpha)\)
and is also preserved.
Thus \(uv\in E(G_{sp})\).
\end{proof}

Each \(D_\alpha\) is the union of two triangles sharing an edge.
Using the preceding lemma, we show that the triangles of \(G_{sp}\) cover all its edges and vertices.

\begin{lemma}\label{lem:triangle-cover}
Every edge and every vertex of \(G_{sp}\) lies on a triangle of \(G_{sp}\).
\end{lemma}

\begin{proof}
We first show that every edge of \(G_{sp}\) lies on a triangle of \(G_{sp}\).
Let \(uv\in E(G_{sp})\).
If \(uv\in E(K(\alpha))\) for some crossing \(\alpha\), then \(uv\in E(D_\alpha)\).
Since \(D_\alpha\subseteq G_{sp}\) is the union of two triangles sharing an edge, \(uv\) lies on one of these triangles.
We may therefore assume that \(uv\) is not an edge of any kite of \(G\).

\begin{claim}\label{cim:t(F)=3}
The edge \(uv\) is uncrossed in \(G\), and every face
\(F\) of \(G^\times\) incident with \(uv\)
satisfies \(t(F)=3\).
\end{claim}

\begin{proof}
Every crossed edge of \(G\) is a diagonal of a kite.
Since \(uv\)  is not an edge of any kite of \(G\), it is uncrossed in \(G\).
Let \(F\) be a face of \(G^\times\) incident with \(uv\).
By Lemmas~\ref{lem:connectivity} and~\ref{lem:true-false},
\(\partial(F)\) is a cycle and \(2\le t(F)\le4\).
If \(t(F)=2\), then \(u,v\) are the only true vertices on \(\partial(F)\).
Since \(\partial(F)\) contains \(uv\) and no two false vertices are adjacent in \(G^\times\), we have \(\partial(F)=uv\alpha u\) for some false vertex \(\alpha\).
Thus \(uv\) is a kite edge of \(K(\alpha)\), a contradiction.
If \(t(F)=4\), Lemma~\ref{lem:four-true-kite} implies that \(G[T(F)]\) is a kite containing \(uv\), again a contradiction.
Hence \(t(F)=3\).
\end{proof}

Now choose a face \(F\) of \(G^\times\) incident with \(uv\).
By Claim~\ref{cim:t(F)=3}, \(T(F)=\{u,v,w\}\)
for some true vertex \(w\).
Since these are the only true vertices on \(\partial(F)\),
they are pairwise consecutive, so
\(B(F)=\{uv,uw,vw\}\).
By Lemma~\ref{lem:retained-boundary-pairs},
all three edges belong to \(G_{sp}\).
Thus \(uv\) lies on the triangle \(uvwu\) in \(G_{sp}\), completing the proof for edges.

We now show that every vertex of \(G_{sp}\)
also lies on a triangle of \(G_{sp}\).
Let \(u\in V(G_{sp})=V(G)\), and choose a face \(F\)
of \(G^\times\) incident with \(u\).
Since \(\partial(F)\) is a cycle and \(t(F)\ge2\),
there is a true vertex \(v\ne u\) consecutive to \(u\)
on \(\partial(F)\).
Then \(uv\in B(F)\subseteq E(G_{sp})\).
The assertion for edges gives a triangle containing
\(uv\), and hence \(u\).
\end{proof}

\section{A \(K_3\)-extension sequence for \(G_{sp}\)}
\label{sec:triangle-connectivity}

Throughout this section, let \(G\) be a maximal WIC-plane
graph with \(n(G)\ge3\), and let \(G_{sp}\) be the spanning
plane subgraph of \(G\) constructed in Section~\ref{sec:plane-subgraph}.
We show that \(G_{sp}\) can be constructed from a triangle by repeatedly applying the following extension operation.
To describe this process, we introduce the following definition, adapting the terminology and formulation of the \(K_4\)-extensions used by Huang et al.~\cite{YQ2025}.

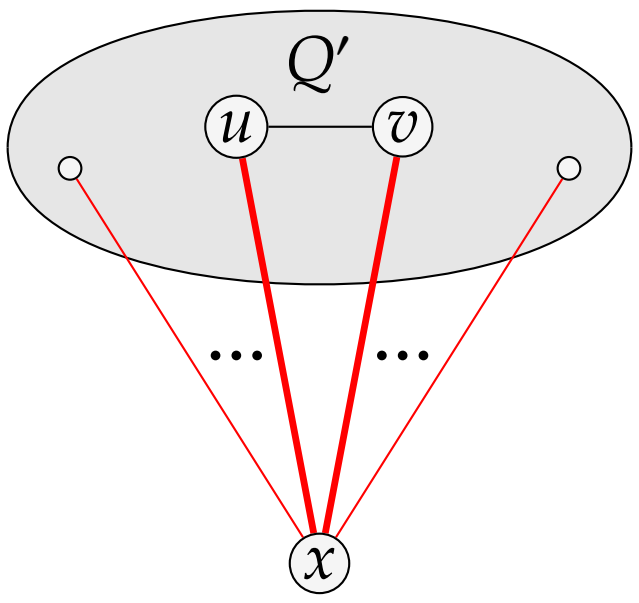
\begin{figure}[h!]
  \centering
\begin{tikzpicture}[scale=0.55]
	\begin{pgfonlayer}{nodelayer}
		\node [style=none] (0) at (-3.75, 2) {};
		\node [style=none] (1) at (3.75, 2) {};
		\node [style=whitenode] (2) at (0, -3) {$x$};
		\node [style=whitenode] (3) at (-1, 2.25) {$u$};
		\node [style=whitenode] (4) at (1, 2.25) {$v$};
		\node [style=whitenode] (5) at (-3, 1.75) {};
		\node [style=whitenode] (6) at (3, 1.75) {};
		\node [style=blacknode] (7) at (-1.25, -0.5) {};
		\node [style=blacknode] (8) at (-1, -0.5) {};
		\node [style=blacknode] (9) at (-0.75, -0.5) {};
		\node [style=blacknode] (10) at (0.75, -0.5) {};
		\node [style=blacknode] (11) at (1, -0.5) {};
		\node [style=blacknode] (12) at (1.25, -0.5) {};
		\node [style=none] (13) at (0, 3) {$Q'$};
	\end{pgfonlayer}
	\begin{pgfonlayer}{edgelayer}
\fill[gray!20, even odd rule] (0.center) [bend left=90, looseness=0.75] to (1.center) [bend left=90, looseness=0.75] to (0.center);
		\draw [bend left=90, looseness=0.75] (0.center) to (1.center);
		\draw [bend right=90, looseness=0.75] (0.center) to (1.center);
		\draw (3) to (4);
		\draw [style=rededge_thick] (3) to (2);
		\draw [style=rededge_thick] (4) to (2);
		\draw [style=rededge] (5) to (2);
		\draw [style=rededge] (6) to (2);
	\end{pgfonlayer}
\end{tikzpicture}
\caption{A \(K_3\)-extension of \(Q'\) through \(T=uvxu\).
The thin red edges indicate possible additional edges
from \(x\) to other vertices of \(Q'\).}
\label{fig:triangle-extension}
\end{figure}

\begin{definition}[\(K_3\)-extension]
\label{def:triangle-extension}
Let \(Q\) be a simple graph and let \(Q'\) be a
vertex-induced subgraph of \(Q\).
If \(T\) is a triangle of \(Q\) with
\(|V(T)\cap V(Q')|=2\), then
\(Q''=Q[V(Q')\cup V(T)]\) is called a
\emph{\(K_3\)-extension} of \(Q'\) through \(T\).
The triangle \(T\) is called a \emph{\(K_3\)-link}
from \(Q'\) to \(Q''\);
see Figure~\ref{fig:triangle-extension}.
\end{definition}

Each \(K_3\)-extension adds exactly one vertex
and at least two edges.
To construct a \(K_3\)-extension sequence of \(G_{sp}\), we use
the triangle graph, a notion studied
in~\cite{TB2010,AL2016}.
For a simple graph \(Q\), the \emph{triangle graph}
\(\Gamma(Q)\) has one vertex \(v_T\) for each triangle
\(T\) of \(Q\).
Two distinct vertices \(v_T\) and \(v_{T'}\)
are adjacent if and only if \(T\) and \(T'\)
share an edge.

Bohman et al.~\cite{TB2010} give
the corresponding edge bound for the union
of the triangles in a component of the triangle graph.
They also use a construction that starts from
any triangle and successively adds vertices
through triangles~\cite{TB2010}.
For completeness, we formulate and prove
the following lemma in terms of \(K_3\)-extensions.
Both the edge bound and the extension sequence
will be used below.

\begin{lemma}\label{lem:triangle-extension-count}
Let \(Q\) be a simple graph on \(n\ge3\) vertices.
Suppose that every vertex of \(Q\) lies on a triangle
and that \(\Gamma(Q)\) is connected.
Then, for any triangle \(Q_0\) of \(Q\), there is a sequence
\(Q_0,Q_1,\ldots,Q_{n-3}=Q\) of vertex-induced subgraphs
of \(Q\) such that \(Q_i\) is a \(K_3\)-extension
of \(Q_{i-1}\) for \(1\le i\le n-3\).
Consequently, \(e(Q)\ge2n-3\).
\end{lemma}

\begin{proof}
Let \(Q_0\) be any triangle of \(Q\).
Since \(Q\) is simple, \(Q_0\) is a vertex-induced subgraph of \(Q\).
Suppose that a vertex-induced subgraph \(Q_i\) of $Q$
containing \(Q_0\) has been constructed,
and let \(S=V(Q_i)\).
If \(S=V(Q)\), the construction is complete.
Otherwise, since every vertex of \(Q\)
lies on a triangle,
some triangle of $Q$ contains a vertex outside \(S\).

Since \(\Gamma(Q)\) is connected, there is a sequence
\(T_0,\ldots,T_r\) of triangles of \(Q\)
whose corresponding vertices form a path in \(\Gamma(Q)\),
where \(T_0=Q_0\) and \(V(T_r)\nsubseteq S\).
Let \(j\) be the least index such that
\(V(T_j)\nsubseteq S\).
Then \(j\ge1\) and \(V(T_{j-1})\subseteq S\).
The triangles \(T_{j-1}\) and \(T_j\) share an edge,
since their corresponding vertices are adjacent
in \(\Gamma(Q)\).
Both endpoints of this edge lie in \(S\),
whereas \(T_j\) has a vertex outside \(S\).
Hence $|V(T_j)\cap S|=2$.
It follows that
\(Q_{i+1}=Q[S\cup V(T_j)]\)
is a \(K_3\)-extension of \(Q_i\) through \(T_j\).

Each extension adds exactly one vertex.
Thus, after \(n-3\) extensions, we obtain an induced
subgraph of \(Q\) with vertex set \(V(Q)\), which is \(Q\) itself.
Since each extension adds at least two edges, $e(Q)\ge3+2(n-3)=2n-3$.
\end{proof}

By Lemma~\ref{lem:triangle-cover}, every edge and vertex
of \(G_{sp}\) lies on a triangle.
To derive a lower bound on \(e(G_{sp})\) from
Lemma~\ref{lem:triangle-extension-count},
it remains to prove that \(\Gamma(G_{sp})\) is connected.

\begin{lemma}\label{lem:triangle-connected}
The graph \(\Gamma(G_{sp})\) is connected.
\end{lemma}

\begin{proof}
By Lemma~\ref{lem:triangle-cover}, every edge of \(G_{sp}\) lies on a triangle of \(G_{sp}\).
For each \(e\in E(G_{sp})\), the vertices \(v_T\) corresponding to triangles \(T\) of \(G_{sp}\) that contain \(e\) form a nonempty clique in \(\Gamma(G_{sp})\), 
since any two distinct such triangles share \(e\).
Let \(\gamma(e)\) denote the connected component of \(\Gamma(G_{sp})\) containing this clique.
Thus, for \(e_1,e_2\in E(G_{sp})\), 
the equality \(\gamma(e_1)=\gamma(e_2)\) means that all triangles of \(G_{sp}\) containing \(e_1\) or \(e_2\) correspond to vertices in the same component of \(\Gamma(G_{sp})\).

Recall that, for each crossing \(\alpha\) of \(G\), \(D_\alpha=K(\alpha)-d_\alpha\) is a subgraph of \(G_{sp}\) consisting of two triangles sharing an edge.
These triangles correspond to adjacent vertices of \(\Gamma(G_{sp})\), and every edge of \(D_\alpha\) lies on at least one of them.
It follows that \(\gamma(e_1)=\gamma(e_2)\) for all \(e_1,e_2\in E(D_\alpha)\).

By Lemma~\ref{lem:retained-boundary-pairs},
\(B(F)\subseteq E(G_{sp})\) for every face \(F\) of \(G^\times\).
We first show that each face of \(G^\times\) determines a component of \(\Gamma(G_{sp})\).

\begin{claim}\label{clm:face-kappa}
For every face \(F\) of \(G^\times\), all triangles of \(G_{sp}\) containing an edge of \(B(F)\) correspond to vertices in the same component of \(\Gamma(G_{sp})\).
\end{claim}

\begin{proof}
By Lemmas~\ref{lem:connectivity} and~\ref{lem:true-false}, \(\partial(F)\) is a cycle and \(2\le t(F)\le4\).
If \(t(F)=2\), then \(B(F)=\{e\}\) for some edge \(e\), and the assertion follows from the definition of \(\gamma(e)\).
If \(t(F)=3\), the three true boundary vertices are pairwise consecutive, so \(B(F)\) consists of the three edges joining them.
Since \(B(F)\subseteq E(G_{sp})\), these edges form a triangle \(T\) in \(G_{sp}\).
Every triangle of \(G_{sp}\) containing an edge of \(B(F)\) corresponds either to the vertex \(v_T\) or to a neighbor of \(v_T\) in \(\Gamma(G_{sp})\).
Thus all these vertices lie in the component containing \(v_T\).
Finally, if \(t(F)=4\), Lemma~\ref{lem:four-true-kite} gives \(G[T(F)]=K(\alpha)\) for some crossing \(\alpha\).
Hence \(B(F)\subseteq E(K(\alpha))\cap E(G_{sp})=E(D_\alpha)\).
Since \(\gamma(e_1)=\gamma(e_2)\) for all \(e_1,e_2\in E(D_\alpha)\), the assertion follows.
\end{proof}

Since \(t(F)\ge2\), the set \(B(F)\) is nonempty.
We may therefore denote the component specified
in Claim~\ref{clm:face-kappa} by \(\gamma(F)\).
By definition, \(\gamma(F)=\gamma(e)\)
for every \(e\in B(F)\).
We next show that faces of \(G^\times\) sharing an edge determine the same component of \(\Gamma(G_{sp})\).

\begin{claim}\label{clm:adjacent-face-kappa}
If distinct faces \(F_1,F_2\) share an edge
of \(G^\times\), then \(\gamma(F_1)=\gamma(F_2)\).
\end{claim}

\begin{proof}
Let \(h\in E(G^\times)\) lie on the boundaries
of both \(F_1\) and \(F_2\).
If \(h=uv\) is an uncrossed edge of \(G\), then
\(uv\in B(F_1)\cap B(F_2)\), and hence \(\gamma(F_1)=\gamma(uv)=\gamma(F_2)\).
Otherwise, \(h=u\alpha\) for some true vertex \(u\) and false vertex \(\alpha\).
Let \(v,w\) be the true vertices such that \(\partial(F_1)\) contains the subpath \(v\alpha u\) and \(\partial(F_2)\) contains the subpath \(u\alpha w\).
Then \(uv\in B(F_1)\) and \(uw\in B(F_2)\).
Moreover, the half-edge \(\alpha u\) is consecutive to both \(\alpha v\) and \(\alpha w\) in the cyclic order around \(\alpha\), 
so \(uv\) and \(uw\) are kite edges of \(K(\alpha)\).
Thus both lie in \(E(D_\alpha)\), giving \(\gamma(uv)=\gamma(uw)\).
Consequently, $\gamma(F_1)=\gamma(uv)=\gamma(uw)=\gamma(F_2)$.
\end{proof}

Finally, we relate every edge of \(G_{sp}\)
to a face of \(G^\times\).

\begin{claim}\label{clm:edge-face-kappa}
For every \(e\in E(G_{sp})\), there is a face \(F\)
of \(G^\times\) such that \(\gamma(e)=\gamma(F)\).
\end{claim}

\begin{proof}
If \(e\) is uncrossed in \(G\), choose a face \(F\)
of \(G^\times\) incident with \(e\).
Then \(e\in B(F)\), and hence \(\gamma(e)=\gamma(F)\).
Otherwise, let \(\alpha\) be the crossing on \(e\) in \(G\).
Then \(e\in E(D_\alpha)\).
Choose a face \(F\) of \(G^\times\) incident with \(\alpha\), and let \(p\alpha,\alpha q\) be the two edges of \(\partial(F)\) incident with \(\alpha\).
Since these edges are consecutive in the cyclic order around \(\alpha\), \(pq\) is a kite edge of \(K(\alpha)\) and therefore belongs to \(E(D_\alpha)\).
Moreover, \(p,q\) are consecutive true vertices on \(\partial(F)\), so \(pq\in B(F)\).
As both \(e\) and \(pq\) lie in \(E(D_\alpha)\),
we conclude that $\gamma(e)=\gamma(pq)=\gamma(F)$.
\end{proof}

Since the planar dual of \(G^\times\) is connected,
any two faces of \(G^\times\) can be joined by a sequence
of faces in which consecutive faces share an edge.
Claim~\ref{clm:adjacent-face-kappa} therefore implies
that all faces of \(G^\times\) determine the same component \(\gamma_0\) of \(\Gamma(G_{sp})\).
By Claim~\ref{clm:edge-face-kappa}, it follows that \(\gamma(e)=\gamma_0\) for every \(e\in E(G_{sp})\).
Now let \(T\) be any triangle of \(G_{sp}\)
and choose \(e\in E(T)\).
By the definition of \(\gamma(e)\), the vertex \(v_T\)
lies in \(\gamma(e)=\gamma_0\).
Hence every vertex of \(\Gamma(G_{sp})\) lies in
\(\gamma_0\), proving that \(\Gamma(G_{sp})\) is connected.
\end{proof}

Applying Lemma~\ref{lem:triangle-extension-count}
to the spanning plane subgraph \(G_{sp}\) gives the following bound.

\begin{corollary}\label{cor:plane-subgraph-bound}
The spanning plane subgraph \(G_{sp}\) of $G$ satisfies
\(e(G_{sp})\ge2n(G_{sp})-3\).
\end{corollary}

\begin{proof}
By Lemmas~\ref{lem:triangle-cover}
and~\ref{lem:triangle-connected},
every vertex of \(G_{sp}\) lies on a triangle
and \(\Gamma(G_{sp})\) is connected.
The assertion follows from
Lemma~\ref{lem:triangle-extension-count}.
\end{proof}

Restoring the deleted diagonals gives the following
bound for \(G\).

\begin{proposition}\label{prop:edge-crossing-bound}
Every maximal WIC-plane graph \(G\) on \(n\ge3\)
vertices with \(c\) crossings satisfies
\(e(G)\ge2n-3+c\).
\end{proposition}

\begin{proof}
Let \(G_{sp}\) be the spanning plane subgraph
constructed in Section~\ref{sec:plane-subgraph}.
Since \(n(G_{sp})=n\) and \(e(G)=e(G_{sp})+c\),
Corollary~\ref{cor:plane-subgraph-bound} gives
\(e(G)=e(G_{sp})+c\ge2n-3+c\).
\end{proof}

\section{Proof of Theorem~\ref{thm:lower-bound}}
\label{sec:main-proof}

In this section, we complete the proof of Theorem~\ref{thm:lower-bound}.
First, we establish the lower bound by combining
Proposition~\ref{prop:edge-crossing-bound}
with a facial counting argument.
We then construct maximal WIC-plane graphs
attaining the bound.

\subsection{The lower bound}
\label{subsec:lower-bound}

Throughout this subsection, let \(G\) be a maximal
WIC-plane graph with \(n(G)\ge3\).
For convenience, let \(n=n(G)\), \(e=e(G)\),
and \(c=\crn(G)\).
By Lemma~\ref{lem:true-false}, every face of \(G^\times\)
has two, three, or four true boundary vertices.
Let \(f\) denote the total number of faces of \(G^\times\),
including the unbounded face.
For \(i\in\{2,3,4\}\), let \(f_i\) denote the number
of these faces with exactly \(i\) true boundary vertices.
Then \(f=f_2+f_3+f_4\).

We first bound the number of faces of \(G^\times\) with exactly four true boundary vertices.

\begin{lemma}\label{lem:four-true-count}
\(f_4\le c\).
\end{lemma}

\begin{proof}
By Lemma~\ref{lem:four-true-kite}, the four true boundary
vertices of each face \(F\) of \(G^\times\) with \(t(F)=4\)
induce a unique kite \(K(\alpha)\) for some crossing \(\alpha\) of \(G\).
We show that no crossing corresponds to two such faces.

Suppose that two distinct faces \(F_1,F_2\) of \(G^\times\) correspond
to the same crossing \(\alpha\) of \(G\).
Then their true boundary vertices are precisely the four endpoints \(u_1,u_2,u_3,u_4\) of the two edges crossing at \(\alpha\).
In \(G^\times\), all four vertices are adjacent to \(\alpha\).
By Lemma~\ref{lem:connectivity}, both \(\partial(F_1)\) and \(\partial(F_2)\) are cycles.
For each \(i\in\{1,2\}\), we may therefore insert
a new vertex \(z_i\) in \(F_i\) and join it to \(u_1,u_2,u_3,u_4\) by four edges with pairwise disjoint interiors contained in \(F_i\).
Since the two face interiors are disjoint,
all eight edges can be added without crossings.
Together with the four edges incident with \(\alpha\),
they form a copy of \(K_{3,4}\) with bipartition
\(\{\alpha,z_1,z_2\}\) and \(\{u_1,u_2,u_3,u_4\}\),
contradicting planarity.
Thus each crossing of \(G\) corresponds to at most one
face of \(G^\times\) with exactly four true boundary vertices.
Combining this fact with \(c=\crn(G)\), we obtain \(f_4\le c\).
\end{proof}

We next use Euler's formula, the bound \(f_4\le c\),
and a count of incidences between true vertices and faces
to obtain the following inequality.

\begin{lemma}\label{lem:euler-bound}
\(e\ge3n-6+f_2-4c\).
\end{lemma}

\begin{proof}
Clearly, \(G^\times\) has \(n+c\) vertices
and \(e+2c\) edges.
By Lemma~\ref{lem:connectivity}, it is \(2\)-connected
and every face boundary is a cycle.
Euler's formula therefore gives \(f=2-(n+c)+(e+2c)=e+c-n+2\).

We next count incidences between true vertices and faces of $G^\times$.
Since every face boundary is a cycle, each vertex
\(v\in V(G)\) is incident with exactly
\(d_{G^\times}(v)=d_G(v)\) distinct faces of $G^\times$.
On the other hand, each face \(F\) has exactly \(t(F)\) true boundary vertices.
Counting these incidences in two ways yields
\[
\sum_{v\in V(G)}d_G(v)
=\sum_F t(F)
=2f_2+3f_3+4f_4.
\]
Since \(f=f_2+f_3+f_4\), we have
\(2f_2+3f_3+4f_4=3f-f_2+f_4\).
Moreover, the handshaking lemma gives
\(2e=\sum_{v\in V(G)}d_G(v)\),
so \(2e=3f-f_2+f_4\).
Substituting \(f=e+c-n+2\) into this identity
and rearranging gives \(e=3n-6+f_2-f_4-3c\).
By Lemma~\ref{lem:four-true-count}, \(f_4\le c\),
and hence \(e\ge3n-6+f_2-4c\), as required.
\end{proof}

The following proposition strengthens the lower bound in
Theorem~\ref{thm:lower-bound} by taking into account
the number of faces of \(G^\times\) with exactly two
true boundary vertices.

\begin{proposition}\label{pro:strengthened-bound}
\(e\ge(11n-18+f_2)/5\).
\end{proposition}

\begin{proof}
By Proposition~\ref{prop:edge-crossing-bound}
and Lemma~\ref{lem:euler-bound}, we have 
\(e\ge2n-3+c\) and \(e\ge3n-6+f_2-4c\).
Multiplying the first inequality by \(4\)
and adding the second gives
\[
5e\ge4(2n-3)+(3n-6+f_2)=11n-18+f_2.
\]
Dividing by \(5\) yields
\(e\ge(11n-18+f_2)/5\), as required.
\end{proof}

The lower bound in Theorem~\ref{thm:lower-bound}
now follows immediately.

\begin{proof}[\textbf{Proof of the lower bound in Theorem~\ref{thm:lower-bound}}]
\leavevmode\par
Since \(f_2\ge0\),
 Proposition~\ref{pro:strengthened-bound} gives
\[
e\ge\frac{11n-18+f_2}{5}
\ge\frac{11n-18}{5}.
\]
This proves the lower bound in
Theorem~\ref{thm:lower-bound}.
\end{proof}

\begin{figure}[h!]
  \centering
\begin{tikzpicture}[scale=0.5]
	\begin{pgfonlayer}{nodelayer}
		\node [style=whitenode] (0) at (-6, 0) {};
		\node [style=whitenode] (1) at (-2, 0) {};
		\node [style=whitenode] (2) at (2, -2) {};
		\node [style=whitenode] (3) at (6, -2) {};
		\node [style=whitenode] (4) at (-2.5, -4) {};
		\node [style=whitenode] (5) at (-5.5, -4) {};
		\node [style=whitenode] (6) at (2, -4) {};
		\node [style=whitenode] (7) at (6, -4) {};
		\node [style=whitenode] (8) at (2, 0) {};
		\node [style=whitenode] (9) at (6, 0) {};
		\node [style=none] (10) at (-4, -0.75) {\color{blue}$F$};
		\node [style=none] (11) at (4, -2) {\color{blue}$F$};
	\end{pgfonlayer}
	\begin{pgfonlayer}{edgelayer}
		\draw [style=blackthick] (0) to (1);
		\draw [style=blackthick] (1) to (5.center);
		\draw [style=blackthick] (0) to (4.center);
		\draw [style=blackthick] (8.center) to (3);
		\draw [style=blackthick] (9.center) to (2);
		\draw [style=blackthick] (2) to (7.center);
		\draw [style=blackthick] (3) to (6.center);
	\end{pgfonlayer}
\end{tikzpicture}
\caption{The two types of faces of $G^\times$ with exactly two true
boundary vertices.}
\label{fig:two-true-faces}
\end{figure}
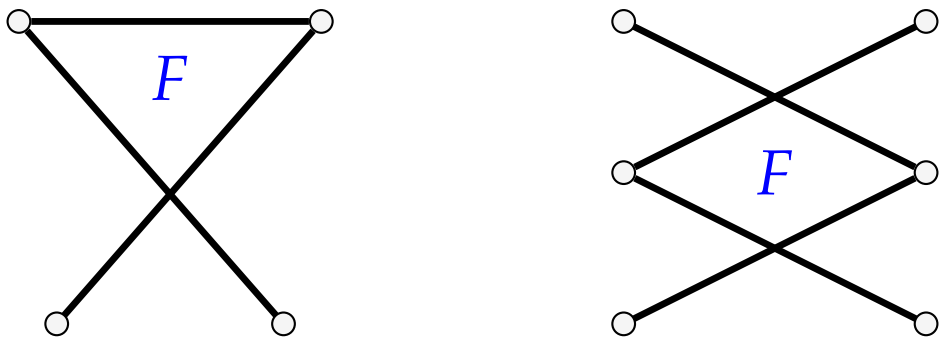

\begin{remark}\label{rem:equality-conditions}
Notably, Proposition~\ref{pro:strengthened-bound} contains more structural information than the lower bound in Theorem~\ref{thm:lower-bound}.
Specifically, its bound also depends on \(f_2\), the number of faces of \(G^\times\) with exactly two true boundary vertices.
Since every face boundary is a cycle and no two false
vertices are adjacent, these faces are precisely false
triangular faces and false \(4\)-faces whose boundaries
alternate between true and false vertices;
see Figure~\ref{fig:two-true-faces}.

In particular, if \(e=(11n-18)/5\), then \(f_2=0\), so neither face type occurs.
In this case, both inequalities used in the proof of
Proposition~\ref{pro:strengthened-bound} hold with equality.
Hence \(e(G_{sp})=e-c=2n-3\) and \(c=(n-3)/5\).
The identity established in the proof of
Lemma~\ref{lem:euler-bound} then yields \(f_4=c\).
Moreover, since each \(K_3\)-extension adds one vertex
and at least two edges, every step in any
\(K_3\)-extension sequence from a triangle to \(G_{sp}\)
must add exactly two edges.
\end{remark}

\subsection{Sharpness}
\label{sec:sharpness}

In this subsection, we construct maximal WIC-plane graphs attaining the bound in Theorem~\ref{thm:lower-bound} for every \(n\ge3\) with \(n\equiv3\pmod5\).
All faces mentioned in this construction are faces of the corresponding planarizations.
For \(n=3\), the bound is attained by \(K_3\).
For the remaining orders, let \(n=5k+3\), where \(k\ge1\).

We begin with an auxiliary graph \(H_k\),
defined as the union of \(k\) copies of \(K_4\)
with vertex sets \(W_i=\{u,v,a_i,b_i\}\),
\(1\le i\le k\), where
\(u,v,a_1,b_1,\ldots,a_k,b_k\) are pairwise distinct.

Draw the first copy with outer boundary cycle
\(ua_1b_1vu\), and draw its diagonals
\(ub_1\) and \(va_1\) inside this cycle,
crossing once at \(\alpha_1\).
This drawing has a face bounded by \(u\alpha_1vu\).

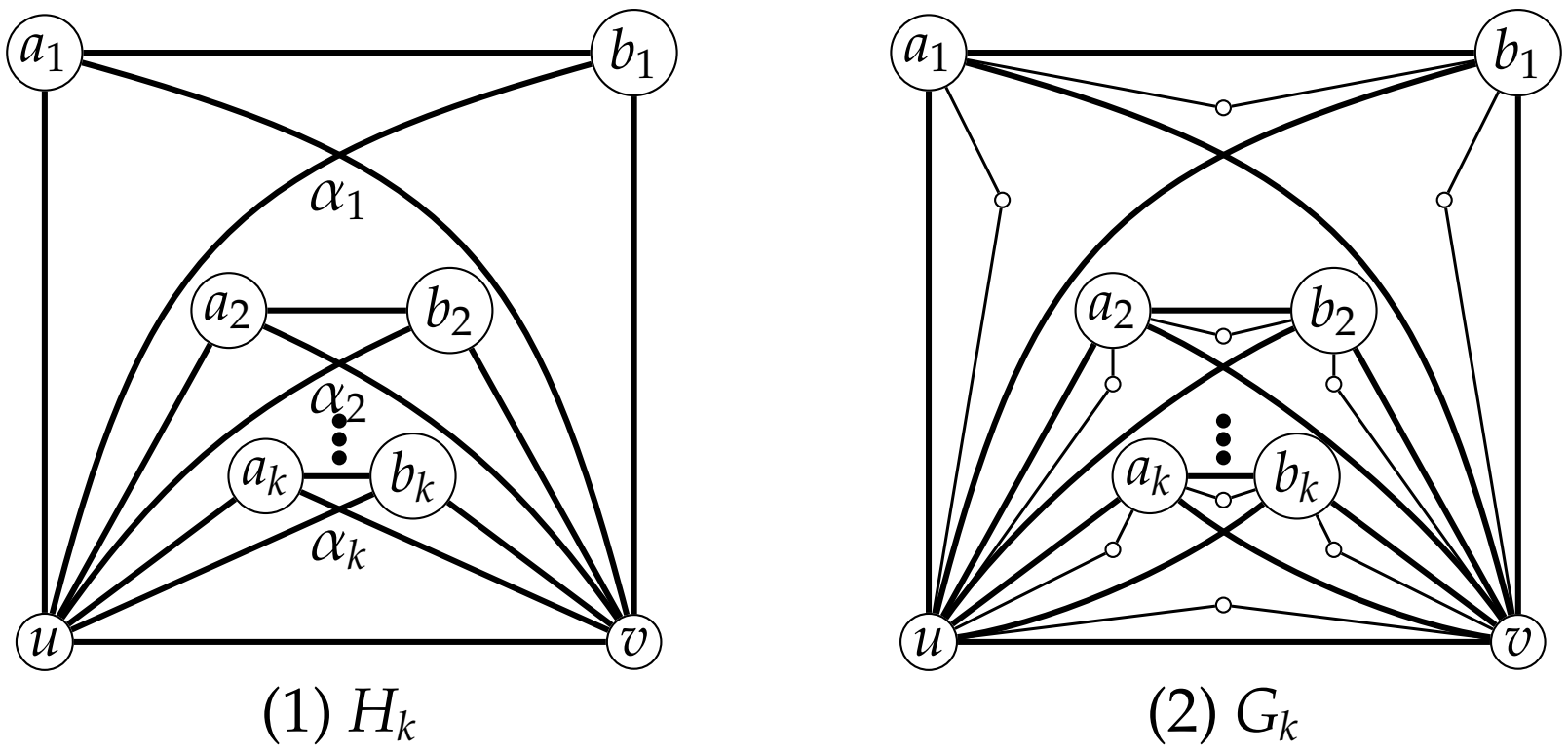
\begin{figure}[htbp]
  \centering
\begin{tikzpicture}[scale=0.5,
whitenode/.style={circle,fill=white,draw=black,inner sep=1pt,font=\small},
blacknode/.style={circle,fill=black,inner sep=1pt},
none/.style={inner sep=0pt},
blackedge/.style={line width=0.2mm},
blackthick/.style={line width=0.4mm}]
	
		\node [style=whitenode] (0) at (-10, 5) {$a_1$};
		\node [style=whitenode] (1) at (-2, 5) {$b_1$};
		\node [style=whitenode] (2) at (-10, -3) {$u$};
		\node [style=whitenode] (3) at (-2, -3) {$v$};
		\node [style=whitenode] (4) at (-7.5, 1.5) {$a_2$};
		\node [style=whitenode] (5) at (-4.5, 1.5) {$b_2$};
		\node [style=whitenode] (6) at (-7, -0.75) {$a_k$};
		\node [style=whitenode] (7) at (-5, -0.75) {$b_k$};
		\node [style=whitenode] (8) at (2, 5) {$a_1$};
		\node [style=whitenode] (9) at (10, 5) {$b_1$};
		\node [style=whitenode] (10) at (2, -3) {$u$};
		\node [style=whitenode] (11) at (10, -3) {$v$};
		\node [style=whitenode] (12) at (4.5, 1.5) {$a_2$};
		\node [style=whitenode] (13) at (7.5, 1.5) {$b_2$};
		\node [style=whitenode] (14) at (5, -0.75) {$a_k$};
		\node [style=whitenode] (15) at (7, -0.75) {$b_k$};
		\node [style=whitenode] (16) at (6, 4.25) {};
		\node [style=whitenode] (17) at (3, 3) {};
		\node [style=whitenode] (18) at (9, 3) {};
		\node [style=whitenode] (19) at (6, 1.15) {};
		\node [style=whitenode] (20) at (6, -1.075) {};
		\node [style=whitenode] (21) at (4.5, 0.5) {};
		\node [style=whitenode] (22) at (7.5, 0.5) {};
		\node [style=whitenode] (23) at (4.5, -1.75) {};
		\node [style=whitenode] (24) at (7.5, -1.75) {};
		\node [style=whitenode] (25) at (6, -2.5) {};
		\node [style=none] (26) at (-6, -4) {$(1)~H_k$};
		\node [style=none] (27) at (6, -4) {$(2)~G_k$};
		\node [style=none] (30) at (-6, -1.75) {$\alpha_k$};
		\node [style=none] (31) at  (-6, 0.25) {$\alpha_2$};
		\node [style=none] (32) at (-6, 3) {$\alpha_1$};
		\node [style=blacknode] (33) at (-6, 0) {};
		\node [style=blacknode] (34) at (-6, -0.25) {};
		\node [style=blacknode] (35) at (-6, -0.5) {};
		\node [style=blacknode] (36) at (6, 0) {};
		\node [style=blacknode] (37) at (6, -0.25) {};
		\node [style=blacknode] (38) at (6, -0.5) {};

		\draw [style=blackthick] (0) to (1);
		\draw [style=blackthick] (1) to (3);
		\draw [style=blackthick] (3) to (2);
		\draw [style=blackthick] (2) to (0);
		\draw [style=blackthick, bend left, looseness=1.25] (0) to (3);
		\draw [style=blackthick, bend right, looseness=1.25] (1) to (2);
		\draw [style=blackthick] (4) to (5);
		\draw [style=blackthick] (2) to (4);
		\draw [style=blackthick] (5) to (3);
		\draw [style=blackthick, bend right=15] (5) to (2);
		\draw [style=blackthick, bend left=15] (4) to (3);
		\draw [style=blackthick] (6) to (7);
		\draw [style=blackthick] (6) to (2);
		\draw [style=blackthick] (7) to (3);
		\draw [style=blackthick] (7) to (2);
		\draw [style=blackthick] (6) to (3);
		\draw [style=blackthick] (8) to (9);
		\draw [style=blackthick] (9) to (11);
		\draw [style=blackthick] (11) to (10);
		\draw [style=blackthick] (10) to (8);
		\draw [style=blackthick, bend left, looseness=1.25] (8) to (11);
		\draw [style=blackthick, bend right, looseness=1.25] (9) to (10);
		\draw [style=blackthick] (12) to (13);
		\draw [style=blackthick] (10) to (12);
		\draw [style=blackthick] (13) to (11);
		\draw [style=blackthick, bend right=15, looseness=0.75] (13) to (10);
		\draw [style=blackthick, bend left=15, looseness=0.75] (12) to (11);
		\draw [style=blackthick] (14) to (15);
		\draw [style=blackthick] (14) to (10);
		\draw [style=blackthick] (15) to (11);
		\draw [style=blackthick, bend left=15, looseness=0.75] (15) to (10);
		\draw [style=blackthick, bend right=15, looseness=0.75] (14) to (11);
		\draw [style=blackedge] (8) to (16);
		\draw [style=blackedge] (16) to (9);
		\draw [style=blackedge] (8) to (17);
		\draw [style=blackedge] (17) to (10);
		\draw [style=blackedge] (9) to (18);
		\draw [style=blackedge] (18) to (11);
		\draw [style=blackedge] (12) to (19);
		\draw [style=blackedge] (19) to (13);
		\draw [style=blackedge] (12) to (21);
		\draw [style=blackedge] (21) to (10);
		\draw [style=blackedge] (13) to (22);
		\draw [style=blackedge] (22) to (11);
		\draw [style=blackedge] (14) to (20);
		\draw [style=blackedge] (20) to (15);
		\draw [style=blackedge] (14) to (23);
		\draw [style=blackedge] (23) to (10);
		\draw [style=blackedge] (25) to (10);
		\draw [style=blackedge] (25) to (11);
		\draw [style=blackedge] (15) to (24);
		\draw [style=blackedge] (24) to (11);
	
\end{tikzpicture}
\caption{The extremal construction:
(1) the auxiliary graph \(H_k\);
(2) the maximal WIC-plane graph \(G_k\).}
\label{fig:extremal-graphs}
\end{figure}

We add the remaining copies successively.
For \(i=2,\ldots,k\), suppose that the first \(i-1\)
copies have been drawn.
Place the new vertices \(a_i,b_i\) in the face
bounded by \(u\alpha_{i-1}vu\) in the current drawing,
and draw the path \(ua_i b_i v\)
with its interior contained in this face.
Together with the existing edge \(uv\), this path
forms the cycle \(ua_i b_i vu\).
Draw the diagonals \(ub_i\) and \(va_i\) inside this
cycle so that they cross exactly once, at \(\alpha_i\).
This introduces no other crossings and creates
a face bounded by \(u\alpha_i vu\).
The resulting drawing of \(H_k\) is shown
in Figure~\ref{fig:extremal-graphs}(1).

Each additional copy replaces one false triangular face by four false triangular faces and one face with four true boundary vertices.
Since the first copy has four false triangular faces, \(H_k\) has \(3k+1\) such faces.
They are bounded by $u\alpha_i a_i u$, $a_i\alpha_i b_i a_i$, $b_i\alpha_i v b_i$ $(1\le i\le k)$, 
and by \(u\alpha_kvu\).
The remaining faces are \(F_1,\ldots,F_k\),
where \(F_1\) is the outer face bounded by
\(uvb_1a_1u\), and, for \(2\le i\le k\),
\(F_i\) is bounded by
\(u\alpha_{i-1}vb_i a_i u\).
Thus the true boundary vertex set of \(F_i\)
is \(W_i\).

The uncrossed edges of \(H_k\) are precisely
\(uv\), \(ua_i\), \( a_i b_i\) and $ b_i v$ $(1\le i\le k)$.
Each is incident with exactly one false
triangular face.
The other incident face is \(F_i\)
for each of \(ua_i,a_i b_i,b_i v\),
and \(F_1\) for \(uv\).

For each uncrossed edge \(pq\) of \(H_k\),
insert a new vertex \(h_{pq}\)
in its incident false triangular face
and join it to \(p\) and \(q\)
by two edges with disjoint interiors
contained in that face.
Denote the resulting drawing by \(G_k\);
see Figure~\ref{fig:extremal-graphs}(2).
Each face of \(H_k\) bounded by \(p\alpha qp\)
is replaced in \(G_k\) by two faces
bounded by \(pqh_{pq}p\) and \(p\alpha qh_{pq}p\).
Both have true boundary vertex set
\(\{p,q,h_{pq}\}\).
The faces \(F_1,\ldots,F_k\) of \(H_k\)
remain unchanged in \(G_k\).
Thus \(G_k\) satisfies the facial conditions for equality
identified in Remark~\ref{rem:equality-conditions}:
\(f_2=0\) and \(f_4=c=k\).

We now verify that \(G_k\) is maximal WIC-plane
and has the required order and size.

\begin{lemma}\label{ex:extremal-maximality}
For every \(k\ge1\), the graph \(G_k\)
is maximal WIC-plane and satisfies
$n(G_k)=5k+3$ and $e(G_k)=11k+3$.
\end{lemma}

\begin{proof}
Each copy of \(K_4\) contributes two vertices other than
\(u,v\) and five edges other than \(uv\).
Hence \(n(H_k)=2k+2\) and \(e(H_k)=5k+1\).
The construction of \(G_k\) from \(H_k\)
adds one vertex and two edges for each of
the \(3k+1\) false triangular faces of \(H_k\).
Hence
\[
\begin{aligned}
n(G_k)&=(2k+2)+(3k+1)=5k+3,\\
e(G_k)&=(5k+1)+2(3k+1)=11k+3.
\end{aligned}
\]

The only crossings of \(G_k\) are
\(\alpha_1,\ldots,\alpha_k\),
and each edge is crossed at most once.
The endpoint set of \(\alpha_i\) is \(W_i=\{u,v,a_i,b_i\}\).
Since \(W_i\cap W_j=\{u,v\}\) for \(i\ne j\),
the drawing is WIC-plane.

It remains to prove maximality.
The true boundary vertex set of each face of \(G_k^\times\) is either
\(W_i\) for some \(i\), or \(\{p,q,h_{pq}\}\)
for some uncrossed edge \(pq\) of \(H_k\).
Each set induces a complete graph, so no edge joining
nonadjacent vertices can be added without a crossing.

Suppose that an edge \(xy\) between nonadjacent vertices of $G_k$
can be added so that the resulting drawing is WIC-plane.
Since no such edge can be added without a crossing,
\(xy\) must cross exactly one edge \(e\), which is
uncrossed in \(G_k\).
The interiors of the two portions of \(xy\) separated
by this crossing lie in the two faces incident with \(e\).
Thus \(x,y\) lie on their respective boundaries.

If \(e=ph_{pq}\) or \(e=qh_{pq}\), both incident faces
have true boundary vertex set \(\{p,q,h_{pq}\}\).
Thus \(x,y\) are already adjacent, a contradiction.
Hence \(e=pq\) is an uncrossed edge of \(H_k\).
Its incident faces in \(G_k\) are the triangular face
bounded by \(pqh_{pq}p\) and a face \(F_i\)
with \(T(F_i)=W_i\); here \(i=1\) when \(pq=uv\).
Since adjacent edges do not cross in a good drawing,
\(x,y\notin\{p,q\}\).
Interchanging \(x,y\) if necessary, we obtain
\(x=h_{pq}\) and \(y\in W_i\setminus\{p,q\}\).
The new crossing and \(\alpha_i\) therefore share
the three endpoints \(p,q,y\), contradicting WIC-planarity.
Hence \(G_k\) is maximal WIC-plane.
\end{proof}

Consequently,
$
e(G_k)=\frac{11n(G_k)-18}{5}.
$
Since the number of edges is an integer,
equality in the bound requires
\(n\equiv3\pmod5\).
Together with \(K_3\), the graphs \(G_k\)
attain the bound for every such \(n\ge3\).
This completes the proof of
Theorem~\ref{thm:lower-bound}.

\section{Concluding remarks and further problems}
\label{sec:concluding-remarks}

Every WIC-planar graph on \(n\ge3\) vertices
has at most \(4n-8\) edges, since this bound
holds for all \(1\)-planar graphs
\cite{RB1984,JP1997,IF2007}.
To see that the bound is sharp, let \(G\) be an
optimal \(1\)-planar graph.
By~\cite{YS2010}, \(G\) admits a drawing obtained
from a \(3\)-connected plane quadrangulation \(Q\)
by inserting a pair of crossing diagonals into each face.
The endpoint sets of the crossings are precisely
the boundary vertex sets of the faces of \(Q\).
Since distinct faces of \(Q\) have at most two
common boundary vertices~\cite{LC2024},
this drawing is WIC-plane.
Optimal \(1\)-planar graphs exist for \(n=8\)
and every \(n\ge10\)~\cite{RB1984},
so the upper bound is attained for all these orders.

Theorem~\ref{thm:lower-bound} establishes the sharp linear lower bound for maximal WIC-plane graphs.
We now consider the corresponding minimum-size problem for maximal WIC-planar graphs.
Recall that a WIC-planar graph is maximal if adding any missing edge produces a graph that is not WIC-planar.

\begin{problem}\label{prob:maximal-wic-planar}
Determine the minimum size of a maximal WIC-planar graph of order \(n\).
\end{problem}

By Zhang~\cite[Proposition~1]{XZ2014}, every \(1\)-planar graph admits a WIC-planar drawing.
Hence the classes of WIC-planar and \(1\)-planar abstract graphs coincide, as do their maximal members.
Problem~\ref{prob:maximal-wic-planar} is therefore equivalent to the following problem, studied by Brandenburg et al.~\cite{FJ2013} and Bar\'at and T\'oth~\cite{JB2018};
see also~\cite[Problem~2, p.~66]{SH2020}.

\begin{problem}[{\cite{FJ2013,JB2018,SH2020}}]\label{prob:maximal-one-planar}
Determine the minimum size of a maximal \(1\)-planar graph of order \(n\).
\end{problem}

A maximal \(1\)-planar graph, equipped with any \(1\)-planar drawing, is maximal \(1\)-plane.
Thus the lower bound of Huang et al.~\cite{YQ2025} for maximal \(1\)-plane graphs implies that every maximal WIC-planar graph \(G\) on \(n\ge5\) vertices satisfies
\(e(G)\ge\lceil7n/3\rceil-3\).
For \(k\ge1\), however, the graph \(G_k\) constructed in Subsection~\ref{sec:sharpness} has \(n(G_k)=5k+3\) and $e(G_k)=11k+3<\left\lceil\frac{7(5k+3)}{3}\right\rceil-3$.
Consequently, although \(G_k\) attains the lower bound for maximal WIC-plane graphs, its underlying abstract graph is not maximal WIC-planar.

%
%
%

\end{document}